\documentclass[12pt]{article}
\usepackage[utf8]{inputenc}
\usepackage{extsizes}
\usepackage{amsmath}
\usepackage{environ}
\usepackage[left=0.65in,right=0.65in,top = 0.7in, bottom = 0.7in]{geometry}
\usepackage{graphicx}
\usepackage[toc,page]{appendix}
\usepackage[inline]{enumitem}
\usepackage{multicol}
\usepackage[T1]{fontenc}
\usepackage{multirow}
\usepackage{amssymb}
\usepackage{setspace}
\usepackage{titling}
\usepackage{bigints}
\usepackage{bibentry}
\usepackage{import}
\usepackage{subcaption}
\usepackage{upgreek}
\usepackage{longtable}
\usepackage{bm}
\usepackage{bbm}
\usepackage{algorithm}
\usepackage{siunitx}
\usepackage{algpseudocode}
\usepackage{mathtools, nccmath}
\usepackage{setspace}
\usepackage[mathlines]{lineno}
\usepackage[most]{tcolorbox}
\usepackage{tabularray}
\usepackage{esint}
\usepackage[unicode=true]{hyperref}
\usepackage[nameinlink]{cleveref}
\usepackage{nameref}
\usepackage{booktabs}
\usepackage{collcell}
\usepackage{autobreak}
\usepackage{listings}
\usepackage{pgf,tikz,pgfplots}
\usepackage{asymptote}
\usepackage{fancyhdr}
\usepackage{lscape}
\usepackage{authblk}
\usepackage{pdfpages}
\usepackage{soul}
\pgfplotsset{compat=1.15}
\usepackage{amsthm}
\usepackage{mathrsfs}
\numberwithin{equation}{section}
\usepackage{float}
\usepackage{longfigure}
\usepackage{adjustbox}
\usepackage[english]{babel}
\usetikzlibrary{arrows}
\usetikzlibrary{shapes}
\newcommand*{\currentname}{\@currentlabelname}
\numberwithin{equation}{section}
\counterwithin{algorithm}{section}
\makeatletter
\providecommand*{\theHALG@line}{}
\renewcommand*{\theHALG@line}{\thealgorithm.\arabic{ALG@line}}
\makeatother
\makeatother

\usepackage{mathtools}
\usepackage{upquote}
\usepackage{amsthm}
\usepackage{chngcntr}
\usepackage{apptools}
\usepackage{etoolbox}
\AtAppendix{\counterwithin{theorem}{section}}

\newcommand\mydots{\ifmmode\ldots\else\makebox[1em][c]{.\hfil.\hfil.}\thinspace\fi}

\usepackage{scalerel,stackengine}
\stackMath
\definecolor{qqwuqq}{rgb}{0.,0.39215686274509803,0.}
\definecolor{ududff}{rgb}{0.30196078431372547,0.30196078431372547,1.}
\newsavebox{\measurebox}
\newcommand{\fitRHS}[1]{%
    \sbox{\measurebox}{$\displaystyle #1$}%
    \ifdim\wd\measurebox > 0.9 \linewidth
        \resizebox{0.9 \linewidth}{!}{\usebox{\measurebox}}%
    \else
        \usebox{\measurebox}%
    \fi
}
\usepackage{calc}
\newsavebox{\resizeboxaltbox}
\newcommand{\resizeboxalt}[3]{%
\sbox{\resizeboxaltbox}{#3}%
\ifdim\wd\resizeboxaltbox>#1\relax
    \resizebox{#1}{#2}{\usebox{\resizeboxaltbox}}%
\else
    \usebox{\resizeboxaltbox}%
\fi
}
\makeatletter
\renewcommand\paragraph{\@startsection{paragraph}{4}{\z@}%
  {1.25ex \@plus .5ex \@minus .2ex}
  {.6ex \@plus .2ex}
  {\normalfont\normalsize\itshape}}

\renewcommand\subparagraph{\@startsection{subparagraph}{5}{\z@}%
  {1.25ex \@plus .5ex \@minus .2ex}%
  {.6ex \@plus .2ex}%
  {\normalfont\normalsize\itshape}}
\renewcommand\subsection{\@startsection{subsection}{2}{\z@}%
  {-1.5ex \@plus -.3ex \@minus -.2ex}%
  {1.5ex \@plus .2ex}%
  {\normalfont\large\bfseries}}
\makeatother
\counterwithin{algorithm}{section}
\newcommand{\ignore}[1]{}
\newcommand{\nobibentry}[1]{{\let\nocite\ignore\bibentry{#1}}}

\newtcbtheorem[auto counter]{theo}%
  {Theorem}{fonttitle=\bfseries\upshape,
     arc=0mm, colback=black!5!white,colframe=black!75!black}{theorem}
\hypersetup{
    colorlinks=true,
    linkcolor=blue, 
    citecolor=blue,
    filecolor=magenta,
    urlcolor=cyan
    }

\date{}
\makeatother
\title{Automated Preprocessing of Chemical Reaction Networks with CRNPreprocessor}
\author[1, *]{Georgio Hawi}
\author[1]{Martin Wechselberger}
\affil[1]{School of Mathematics and Statistics, University of Sydney, Sydney, Australia}
\affil[*]{Corresponding author: \href{mailto:georgio.hawi@sydney.edu.au}{georgio.hawi@sydney.edu.au}}
\usepackage{float}
\floatstyle{plaintop}
\restylefloat{table}
\newtheorem{theorem}{Theorem}[section]

\newtheorem{corollary}{Corollary}[section]

\newtheorem{proposition}{Proposition}[section]

\theoremstyle{definition}
\newtheorem*{remark}{Remark}
\newtheorem{definition}{Definition}

\newcommand{\set}[1]{\left \{ #1 \right \}}

\allowdisplaybreaks
\newbool{forpublication}
\usepackage{longtable}
\usepackage[numbers,square,sort&compress]{natbib}
\usepackage{bibunits}
\usepackage{hypernat}
\begin{document}
\maketitle
\begin{bibunit}[vancouver]
\begin{abstract}
Mass-action chemical reaction networks (CRNs) are often formulated with more apparent degrees of freedom than are intrinsic to their dynamics. Additionally, their dimensional variables and rate constants may span several orders of magnitude, while stoichiometric conservation laws can confine trajectories to affine compatibility classes whose dimension may be substantially smaller than the number of species. As such, we have developed algorithms to efficiently preprocess CRNs, combining non-dimensionalisation through CRNNondim \cite{CRNNondimpaper} with conservation-law reduction to simplify the corresponding dimensionless system while removing algebraically redundant state variables. We characterise the admissible reductions, allowing prescribed variables to remain explicit, and establish the correspondence between the full and reduced dynamics under affine reconstruction. Noting that every admissible reduction gives an exact representation of the same invariant dynamics, we consider two approaches for selecting among equivalent charts. Magnitude-based preprocessing minimises the largest logarithmic deviation among the retained variables, while monomial-based preprocessing minimises the total substitution frequency and resolves ties using structural and conditioning criteria. These methods are implemented in the open-source Python package CRNPreprocessor, available at \url{https://github.com/georgio-hawi/crnpreprocessor}, and are applied to two well-known biochemical reaction networks.
\end{abstract}
\section{Introduction}
Mass-action chemical reaction networks (CRNs) constitute one of the most widely used mechanistic modelling frameworks in applied mathematics and the sciences, with applications spanning biology, physics, and chemistry \cite{Strogatz2018, Hethcote2000, Volterra1926, Horn1972, kermack1927contribution}. They provide a particularly useful representation of nonlinear dynamical systems because they separate the stoichiometric structure of the reactions from the monomial kinetics that generate the vector field. This separation underlies much of chemical reaction network theory, in which graph-theoretic and stoichiometric properties are related to qualitative features of the resulting dynamics \cite{Horn1972,Feinberg1987,Feinberg1988,Feinberg2019}. However, as the complexity of biochemical models increases, with greater numbers of species and elementary reaction steps, the corresponding systems may contain substantially more dimensions and parameters than are required to describe how their concentrations evolve over time. In particular, dimensional heterogeneity can obscure the effective parameter dependence and the relative importance of processes operating on disparate time and concentration scales. On the other hand, stoichiometric constraints can make some state variables algebraically redundant, confining each trajectory to an affine subset whose dimension is considerably smaller than that of the ambient concentration space. This motivates developing a preprocessing procedure that addresses both sources of complexity without replacing the original dynamics by an approximation.\\~\\
Non-dimensionalisation addresses the first of these issues by introducing characteristic scales for time and state variables, rewriting the system in terms of dimensionless quantities, and recasting the parameter dependence in terms of combinations invariant under changes of units \cite{Buckingham1914, Barenblatt2003, Strogatz2018}. In addition to reducing the number of free parameters in a model, thereby revealing the effective degrees of freedom and the dimensionless ratios that govern its behaviour, non-dimensionalisation can expose naturally small or large groups from which perturbation analyses and rigorous model reductions may be developed \cite{Goeke2013, Goeke2015, Feliu2022, Lapuz2026}. Furthermore, by rescaling species and time so that typical dimensionless trajectories have comparable magnitudes, it can also mitigate ill-conditioning in subsequent numerical calculations and improve the stability and accuracy of numerical integration \cite{Hairer1996}. Using CRNNondim, an open-source automated non-dimensionalisation package we have developed \cite{CRNNondimpaper}, a dimensional mass-action system may be transformed into a dimensionless CRN whose variables are kept as close to unity as the admissible scalings permit, while its coefficients are expressed through a minimal and structurally simple family of dimensionless generators. Those generators may be written in Laurent or polynomial coordinates, depending on whether inverse powers are retained explicitly or absorbed through the choice of time scale.\\~\\
Non-dimensionalisation alone, however, does not remove the state-space redundancy imposed by stoichiometry. Whenever the dimensionless stoichiometric matrix has rank smaller than the number of species, vectors in its left nullspace define linear conservation laws that restrict every trajectory to a lower-dimensional affine subset determined by the initial condition. Solving these relations for a subset of the concentrations gives an exact reduction, with the eliminated variables recovered affinely from the retained variables at every time. No reaction is discarded and no parameter is assumed to be small, which distinguishes this construction from quasi-steady-state, rapid-equilibrium, or singular perturbation reductions whose validity depends on additional asymptotic hypotheses \cite{Goeke2015, Feliu2022}.\\~\\
The mathematical basis for conservation-law reduction is well established in the literature, where trajectories are confined to affine translates of the stoichiometric subspace, whose intersections with the non-negative orthant are the stoichiometric compatibility classes that are central to classical and modern chemical reaction network theory (CRNT) \cite{Aris1965, Horn1972, Feinberg1987, Feinberg2019}. The elimination of dependent concentrations and their exact reconstruction are also standard components of structural analysis, as developed in Reder's formulation and subsequent computational treatments of conservation laws \cite{Reder1988, SauroIngalls2004, Vallabhajosyula2006}. Several established software systems already automate parts of this preprocessing. PySCeS determines stoichiometric structural properties and computes the kernel and link matrices when a model is loaded \cite{Olivier2005}, COPASI detects mass conservation as part of its structural analysis \cite{Hoops2006}, while libStructural provides portable routines for conservation analysis and the associated matrix decompositions \cite{Bedaso2018}, and Catalyst detects conservation laws and can eliminate conserved species before numerical analysis \cite{Loman2023}. \\~\\
Although conservation-law reduction is exact, it is generally not unique, and even a moderately sized rank-deficient system can admit many choices of species that may be solved for from the same conservation laws, with these choices leading to very different coordinate descriptions of the same invariant dynamics. Eliminating a species that occurs in many reaction monomials can proliferate terms throughout the transformed reaction vector, whereas retaining a variable whose dimensionless trajectory departs substantially from unity can leave the reduced system poorly balanced for numerical computation. Moreover, particular species may have to remain explicit because they are observed experimentally or enter a later asymptotic analysis, so that an arbitrary pivot choice can give a mathematically valid reduction that is nevertheless poorly suited to the analysis that follows. Related optimisation questions have also been considered by Lemaire and Temperville, who developed a greedy algorithm for constructing sparsest equivalent sets of conservation laws \cite{LemaireTemperville2014}. Their objective concerns the choice of a basis for the conservation laws, rather than the choice of species to eliminate from the dynamical system. Feliu and Wiuf developed a framework for the linear elimination of variables in mass-action networks at steady state, characterising graphically which sets of eliminated variables are constrained by a conservation law \cite{FeliuWiuf2012}. Here, by contrast, the elimination is exact along the full dynamics, and the question is which of the admissible eliminations to prefer.\\~\\
In this work, we build on these established methods to develop a mathematical framework and constructive algorithms for selecting among admissible conservation-law reductions, and introduce two complementary preprocessing criteria for choosing between equivalent reductions. Magnitude-based preprocessing uses numerical parameter values and initial data to identify the variables with the largest logarithmic deviation from unity over a selected observation window, then preferentially eliminates those variables subject to the conservation-law constraints. This is designed to leave a retained state vector whose components remain at more comparable magnitudes over the chosen window, and we show that the resulting greedy choice minimises the largest logarithmic deviation among the retained variables. Monomial-based preprocessing instead weights each state variable by the number of reaction monomials in which it occurs and minimises the total weight of the eliminated set. The corresponding primary symbolic objective is a minimum-weight basis problem for which a greedy independent-column algorithm attains the exact optimum \cite{Edmonds1971,Gale1968,Oxley2011}. Only minimum-weight bases then need to be compared according to the further structural and conditioning criteria, which confines the more expensive symbolic reconstruction to a restricted family of candidate charts.\\~\\
The complete procedure is implemented in the open-source Python package CRNPreprocessor, which combines non-dimensionalisation through CRNNondim with conservation-law reduction and automated chart selection, returning the reduced model, reconstruction formulae, and accompanying simulation code and LaTeX report. We illustrate the theory using two curated BioModels systems \cite{BioModels2020}, namely a mechanistic model of Ras guanosine triphosphate (GTP) hydrolysis by neurofibromin \cite{Martin1990,Phillips2003}, and a Raf kinase inhibitory protein (RKIP)-regulated extracellular signal-regulated kinase (ERK) signalling model \cite{Yeung1999,Cho2003}. The required setup is recalled in \Cref{setupsection}, the conservation-law reduction and selection algorithms are developed in \Cref{algosection}, and the resulting biochemical models are presented in \Cref{examplessection}.
\section{Setup\label{setupsection}}
Throughout this work, we assume that $0$ is included in the set of natural numbers.
\subsection{Law of Mass Action}
\begingroup
\predisplaypenalty=10000
CRNs abiding by mass-action kinetics can be represented by a system of ordinary differential equations (ODEs) of the form
\begin{equation}
\frac{d\mathbf{X}}{dT} = SV(\mathbf{X}), \label{maincrnform}
\end{equation}
\endgroup
where $\mathbf{X}\in\mathbb{R}^n_{\geq 0}$ represents a vector of dimensional species concentrations and $T$ is dimensional time. Additionally, $S$ is an $n \times m$ integer matrix encoding the reaction-network structure referred to as the stoichiometric matrix, where $m$ is the number of directed reaction channels. The corresponding reaction vector $V(\mathbf{X}) \in \mathbb{R}^{m}_{\geq 0}$ encodes relevant reactions alongside their rate constants, which, by the law of mass action, can be expressed in the form
\begin{equation}
V_j(\mathbf{X}) = k_j \prod_{i=1}^n X_i^{\nu_{ij}},\quad k_j>0, \nu_{ij}\in \mathbb{N}, \label{eq:rates}
\end{equation}
where $k_j$ is the rate constant corresponding to reaction $j$, and $\nu=(\nu_{ij})$ is a reactant matrix \cite{Horn1972}, with $\nu+S$ entrywise non-negative. We assume that each column of $S$ is nonzero, so that every active reaction has at least one participating species (reactant or product), thereby allowing zeroth-order reactions of the form $\emptyset \to X_i$. We also assume that every species undergoes a nonzero net stoichiometric change in at least one reaction, so that each row of $S$ is nonzero.
\subsection{Non-dimensionalisation}
We can non-dimensionalise \eqref{maincrnform} by rescaling time and species via
\begin{align}
    T &= K_{T}t, \label{Tscaling}\\
    X_i &= K_i x_{i}, \quad \text{for $i \in \mathcal{I}:=\set{1,\dots,n}$,} \label{Xscaling}
\end{align}
where $K_i>0$ for all $i \in \mathcal{I}$ are species scales, $K_T>0$ is a time scale, and we denote $\mathbf{x}=[x_1,x_2,\dots,x_{n}]^\intercal$ \cite{Buckingham1914, Strogatz2018}. Importantly, $t$ and all elements in $\mathbf{x}$ are dimensionless. \\~\\
It is easy to see that \eqref{Xscaling} is equivalent to
\begin{equation}
    \mathbf{X} = \mathcal{K}\mathbf{x}, \quad \text{where $\mathcal{K}=\operatorname{diag}\left(\left(K_i\right)_{i\in\mathcal{I}}\right)$}. 
\end{equation}
We note that in general, if $\mathbf{X} = \mathcal{K}\mathbf{x}$, where $\mathcal{K}$ is diagonal and invertible, and $T=K_T t$, then 
\begin{equation}
    \frac{d\mathbf{x}}{dt} = \mathcal{K}^{-1}\frac{d\mathbf{X}}{dt} = \mathcal{K}^{-1}K_T\frac{d\mathbf{X}}{dT} = \mathcal{K}^{-1}SK_TV(\mathcal{K}\mathbf{x}) = \tilde{S}\tilde{V}(\mathbf{x}), \label{nondimform}
\end{equation}
where $\mathcal{K}^{-1}=\operatorname{diag}\left(\left(K_i^{-1}\right)_{i\in\mathcal{I}}\right)$. In practice, it is natural to set $K_i=X_i(0)$ if $X_i(0)>0$, so that $x_i(0)=1$, and to choose the remaining rescaling factors from this set of $K_i$. This normalises the nonzero initial values, although the magnitudes attained later depend on the dynamics \cite{CRNNondimpaper}.
\subsection{Conservation Laws\label{conslawtheory}}
We must also consider that the network structure encoded in the $n\times m$ stoichiometric matrix $\tilde{S}$, where $m$ is the number of reaction channels, may contain redundancies due to $\tilde{S}$ not being full row rank. Thus, the unrestricted stoichiometric dynamics evolve in an $r$-dimensional invariant affine space of $\mathbb{R}^n$, where $r=\operatorname{rank}(\tilde{S})$, and the physical dynamics are restricted to its intersection with the non-negative orthant. \\~\\
We assume that $1\leq r < n$, so that $\tilde{S}$ is not full row rank. This implies there exists a corresponding $(n-r)\times n$ matrix, $L$, such that $\operatorname{rank}(L) = n-r$, and $L\tilde{S} = \mathbb{O}_{n-r,m}$. Thus, the rows of $L$ form a basis of the left nullspace of $\tilde{S}$, and from \eqref{nondimform}, we have that $\frac{d\mathbf{x}}{dt} = \tilde{S}\tilde{V}(\mathbf{x})$, so that $L \frac{d\mathbf{x}}{dt} = \mathbb{O}_{n-r}$. Thus, the row space of $L$ is the orthogonal complement of the stoichiometric subspace, while the initial condition $\mathbf{x}_0$ determines the invariant affine translate and the corresponding non-negative stoichiometric compatibility class, defined in \Cref{nonnegstoichclass}.
\begin{definition}\label{nonnegstoichclass}
    The dimensionless \textbf{non-negative stoichiometric compatibility class} of the CRN defined in \eqref{nondimform} is given by
    \begin{equation}
    \mathcal{A}_{\tilde{S}}:= \set{\mathbf{x}\in\mathbb{R}^n_{\geq 0} \mid L(\mathbf{x}-\mathbf{x}_0)=\mathbb{O}_{n-r}}. \label{nonnegstoichclasseqn}
    \end{equation} 
\end{definition}
The unrestricted affine stoichiometric space is obtained by replacing $\mathbb{R}^n_{\geq 0}$ by $\mathbb{R}^n$ in \eqref{nonnegstoichclasseqn}. Clearly, $\mathcal{A}_{\tilde{S}}$ defines $n-r$ independent linear conservation laws, corresponding to conserved quantities given by the components of $L\mathbf{x}$. These conservation laws can be solved simultaneously as a graph over $r$ retained coordinates when no variable is required to remain explicit. If $\Phi$ denotes the corresponding reconstruction map, the physical reduced chart domain is
\begin{equation}
    \mathcal{D}_y:=\left\{\mathbf{y}\in\mathbb{R}^r_{\geq 0}\,\middle|\,\Phi(\mathbf{y})\in\mathbb{R}^n_{\geq 0}\right\}.
\end{equation}
This gives an exact $r$-dimensional model reduction on $\mathcal{D}_y$ to
\begin{equation}
    \frac{d\mathbf{y}}{dt}=\hat{S}\hat{V}(\mathbf{y}),
\end{equation}
where $\hat{S}$ is an $r \times m$ matrix of full row rank, and $\hat{V}(\mathbf{y})$ is the transformed dimensionless reaction vector.
\section{Conservation-Law Reduction and Chart Selection\label{algosection}}
It is important to note that replacing $L$ by $AL$ with $A\in\operatorname{GL}_{n-r}(\mathbb{R})$ changes neither $\mathcal{A}_{\tilde{S}}$ nor the family of admissible eliminated coordinate sets, so feasibility depends only on the row space of $L$, rather than on a particular choice of nullspace basis of $\tilde{S}$. Using this observation, we now characterise the reductions obtained by solving the linear conservation laws for a subset of the state variables, including the case in which prescribed variables must remain explicit. In the following, we denote $q:=n-r$, and for a finite index set $I$ and a matrix $M$, we write $M_{[:,I]}$ for the submatrix formed by the columns indexed by $I$, so that if $J$ is also an index set, then $M_{[J,I]}$ denotes the corresponding row--column submatrix.
\subsection{Exact Reduction by Conservation Laws\label{sec:conservation-reduction}}
Let $F\subseteq\mathcal{I}$ denote the indices that must be retained, noting that $F$ may be empty, and denote $C:=\mathcal{I}\setminus F$. Although $L$ has $q$ independent rows, retaining the coordinates indexed by $F$ may lower the rank of the conservation columns available for elimination, motivating us to define
\begin{equation}
    q_F:=\operatorname{rank}(L_{[:,C]})\leq q. \label{eq:effective-conservation-rank}
\end{equation}
If $q_F=0$, no coordinate can be eliminated and there is no chart-selection problem, so henceforth we assume that $q_F\geq 1$. Choose the lexicographically first set of $q_F$ row indices of $L$ for which the corresponding restrictions to $C$ are independent, denote the resulting matrix by $L^F\in \operatorname{Mat}_{q_F, n}(\mathbb{R})$, and let $\mathbf{c}^F=L^F\mathbf{x}_0$.
\begin{proposition}[Maximality]
On the unrestricted affine conservation set, at most $q_F$ coordinates outside $F$ can be solved for as a graph over the remaining coordinates. Moreover, there exists a set $E\subseteq C$ with $|E|=q_F$ such that $L^F_{[:,E]}$ is nonsingular, and hence $q_F$ coordinates can always be eliminated. \label{prop:maximal-elimination}
\end{proposition}
\begin{proof}
The coordinates indexed by $E\subseteq C$ can be written as a function of the remaining coordinates on the unrestricted affine set if and only if no nonzero $\mathbf{v}\in\ker L$ is supported on $E$, that is, if and only if $L_{[:,E]}$ has full column rank $|E|$, and therefore $|E|\leq\operatorname{rank}(L_{[:,C]})=q_F$. Moreover, since the restrictions to $C$ of the rows of $L$ not used in $L^F$ are linear combinations of those of $L^F$, we have $\operatorname{rank}(L_{[:,E]})=\operatorname{rank}(L^F_{[:,E]})$ for every $E\subseteq C$. Conversely, since $L^F_{[:,C]}$ has rank $q_F$, it contains $q_F$ independent columns, whose indices form a set $E$ for which $L^F_{[:,E]}$ is nonsingular.
\end{proof}
Thus, when $q_F=q$, all conservation laws may be used in the reduction, whereas when $q_F<q$, the maximal reduction retains $n-q_F$ coordinates and is only partial. We now fix a feasible eliminated set $E\subseteq C$ with $|E|=q_F$, let $R=\mathcal{I}\setminus E$, and, after ordering the coordinates as $(E,R)$, write
\begin{equation}
    L^F\mathbf{x}=L_E\mathbf{x}_E+L_{R}\mathbf{x}_{R}=\mathbf{c}^{F}, \qquad L_E:=L^F_{[:,E]}, \quad L_{R}:=L^F_{[:,R]}. \label{eq:conservation-blocks}
\end{equation}
Since $L_E$ is nonsingular, the eliminated coordinates are recovered affinely from the retained coordinates according to
\begin{equation}
    \mathbf{x}_E=\phi_E(\mathbf{x}_{R}):=L_E^{-1}(\mathbf{c}^{F}-L_{R}\mathbf{x}_{R}). \label{eq:affine-reconstruction}
\end{equation}
We let $P_E$ and $P_{R}$ denote the coordinate projections onto the eliminated and retained indices, respectively, and define $\Phi_E:\mathbb{R}^{|R|}\to\mathbb{R}^n$ by inserting $\mathbf{y}$ into the coordinates indexed by $R$ and $\phi_E(\mathbf{y})$ into those indexed by $E$. Requiring both sets of coordinates to remain non-negative gives the admissible reduced domain as
\begin{equation}
    \mathcal{D}_E:=\set{\mathbf{y}\in\mathbb{R}^{|R|}_{\geq 0}\left.\mid \right.\phi_E(\mathbf{y})\in\mathbb{R}^{|E|}_{\geq 0}}. \label{eq:reduced-domain}
\end{equation}
When $q_F<q$, subtracting suitable linear combinations of the selected conservation rows from the unused rows gives $q-q_F$ independent residual laws supported entirely on $F$, so the original compatibility class corresponds to $\set{\mathbf{y}\in\mathcal{D}_E\mid L(\Phi_E(\mathbf{y})-\mathbf{x}_0)=\mathbb{O}_q}.$ Although the reduced system has $n-q_F$ coordinates, these residual constraints leave its underlying affine compatibility spaces $r$-dimensional, and they are preserved by the reduced dynamics when $\mathbf{y}(0)=P_{R}\mathbf{x}_0$.\\~\\
For the dimensionless vector field $f(\mathbf{x})=\tilde{S}\tilde{V}(\mathbf{x})$, the reduced dynamics are obtained by evaluating the full vector field on the affine reconstruction and projecting onto the retained coordinates, so that
\begin{equation}
    \frac{d\mathbf{y}}{dt} =f_E^{\mathrm{red}}(\mathbf{y}):=P_{R} f(\Phi_E(\mathbf{y})). \label{eq:reduced-vector-field}
\end{equation}
Equivalently, upon setting $\hat{S}=P_{R}\tilde{S}$ and $\hat{V}(\mathbf{y})=\tilde{V}(\Phi_E(\mathbf{y}))$, one obtains
\begin{equation}
    \frac{d\mathbf{y}}{dt}=\hat{S}\hat{V}(\mathbf{y}). \label{eq:reduced-factorisation}
\end{equation}
The reduced system \eqref{eq:reduced-factorisation} has dimension $n-q_F$, with $\hat{S}$ having rank $r$ since $P_R$ is injective on $\operatorname{im}\tilde{S}=\ker(L)$ (as no nonzero element of $\ker L$ is supported on $E$). When $q_F=q$, the reduced system has dimension $r$ and $\hat{S}$ has full row rank, but when $q_F<q$, the reduction is only partial, and the residual conservation laws supported on $F$ are retained in \eqref{eq:reduced-factorisation}.
\begin{theorem}[Exactness of the affine reduction]
The map $P_{R}$ restricts to a bijection from the non-negative slice of the affine set $L^F\mathbf{x}=\mathbf{c}^{F}$ onto $\mathcal{D}_E$, with inverse $\Phi_E$. If $\mathbf{x}(t)$ solves the full dimensionless system within this slice, then $\mathbf{y}(t)=P_{R}\mathbf{x}(t)$ solves \eqref{eq:reduced-vector-field}. Conversely, if $\mathbf{y}(t)$ solves \eqref{eq:reduced-vector-field} in $\mathcal{D}_E$, then $\mathbf{x}(t)=\Phi_E(\mathbf{y}(t))$ solves the full dimensionless system. \label{thm:exactness}
\end{theorem}
\begin{proof}
The bijectivity assertion follows directly from \eqref{eq:affine-reconstruction}, while the forward dynamical statement immediately follows by applying $P_{R}$ to \eqref{nondimform}. For the converse, differentiating $L_E\phi_E(\mathbf{y})+L_{R}\mathbf{y}=\mathbf{c}^{F}$ gives
\begin{equation}
    \frac{d}{dt}\phi_E(\mathbf{y})=-L_E^{-1}L_{R}\frac{d\mathbf{y}}{dt}. \label{ident1}
\end{equation}
On the other hand, because $L^Ff(\mathbf{x})=L^F\tilde{S}\tilde{V}(\mathbf{x})=0$, the eliminated coordinates of $f(\Phi_E(\mathbf{y}))$ satisfy
\begin{equation}
    L_E P_E f(\Phi_E(\mathbf{y}))+L_{R} P_{R} f(\Phi_E(\mathbf{y}))=0. \label{ident2}
\end{equation}
Combining \eqref{ident1} and \eqref{ident2} with \eqref{eq:reduced-vector-field} shows that the derivative of $\phi_E(\mathbf{y}(t))$ coincides with $P_Ef(\Phi_E(\mathbf{y}(t)))$, and since the retained coordinates agree by definition, it follows that $d\Phi_E(\mathbf{y}(t))/dt=f(\Phi_E(\mathbf{y}(t)))$.
\end{proof}
Moreover, $\mathcal{D}_E$ is forward invariant under \eqref{eq:reduced-vector-field}, since $\Phi_E(\mathbf{y}(t))$ solves the full mass-action system, whose non-negative orthant is forward invariant.
\begin{proposition}[Row-basis invariance]
Let $A\in\operatorname{GL}_{q_F}(\mathbb{R})$ and replace $L^F$ and $\mathbf{c}^{F}$ by $AL^F$ and $A\mathbf{c}^{F}$, respectively. A set $E$ is feasible before the replacement if and only if it is feasible afterwards, and its affine reconstruction map is unchanged. \label{prop:row-basis-invariance}
\end{proposition}
\begin{proof}
The matrix $AL_E$ is nonsingular precisely when $L_E$ is nonsingular, and, moreover,
\begin{equation}
    (AL_E)^{-1}(A\mathbf{c}^{F}-AL_{R}\mathbf{y}) =L_E^{-1}(\mathbf{c}^{F}-L_{R}\mathbf{y}).\qedhere
\end{equation}
\end{proof}
Consequently, for the fixed matrix $L^F$, every feasible set $E$ in \Cref{sec:conservation-reduction} gives an exact representation of the dynamics on the same invariant slice. To select among these equivalent charts, we consider a magnitude-based criterion, which minimises the largest logarithmic deviation among the retained variables, and a monomial-based criterion, which first minimises the total substitution frequency and then compares tied candidates using structural and conditioning criteria.
\subsection{Magnitude-Based Chart Selection\label{sec:magnitude-rule}}
For a given CRN, suppose that numerical parameter values and initial data have been specified, and that the resulting system has been non-dimensionalised and integrated from $\mathbf{x}_0$ to the end of the dimensionless image of $[T_\mathrm{min}, T_\mathrm{max}]$, denoted $[t_\mathrm{min}, t_\mathrm{max}]$, where $T_\mathrm{min} \geq 0$, with every dimensionless state variable remaining positive throughout this interval. If any species has zero initial concentration, the observation window must begin at $T_\mathrm{min}>0$ and must be chosen so that every species is positive throughout it, since the logarithmic criterion is undefined on a window containing a zero concentration. To keep the retained variables at comparable magnitudes throughout the time interval, it is natural to penalise reciprocal deviations from unity symmetrically, so that a dimensionless variable of magnitude $10$ incurs the same penalty as one of magnitude $0.1$, with this reciprocity leading naturally to an objective formulated in terms of logarithmic deviations. For each state, let
\begin{equation}
    m_i^-:=\min_{t \in [t_\mathrm{min}, t_\mathrm{max}]} x_i(t), \qquad m_i^+:=\max_{t \in [t_\mathrm{min}, t_\mathrm{max}]} x_i(t), \label{eq:dimensionless-window-range}
\end{equation}
and define
\begin{equation}
    \delta_i=\max\set{|\log{m_i^-}|,|\log{m_i^+}|}. \label{eq:magnitude-deviation-priority}
\end{equation}
To perform magnitude-based preprocessing, order the variables eligible for elimination in decreasing order of $\delta_i$, breaking any ties by state index, and scan the corresponding columns of $L^F$ in this order, selecting a column precisely when its inclusion increases the rank and terminating once $q_F$ columns have been chosen. The resulting set $E_{\mathrm{mag}}$ therefore preferentially eliminates those variables exhibiting the largest logarithmic deviations over the observation window, thereby preventing them from entering the retained state vector.
\begin{algorithm}[H]
    \caption{Magnitude-based chart selection \label{alg:magnitude}}
    \begin{algorithmic}[1]
    \Require A non-dimensionalised CRN $(\tilde{S},\tilde{V})$, numerical values for its dimensionless parameters, dimensionless initial data $\mathbf{x}_0$, a forced-retained set $F$, and a time window on which every state is positive.
    \State Set $\mathcal{I}=\set{1,\dots,n}$ and $C=\mathcal{I}\setminus F$.
    \State Compute, using a fixed deterministic convention, a full-row-rank matrix $L$ whose rows form a basis of $\ker(\tilde{S}^{\intercal})$.
    \State Compute $q_F=\operatorname{rank}(L_{[:,C]})$ and choose the lexicographically first set of $q_F$ row indices of $L$ for which the corresponding restrictions to $C$ are independent to form $L^F$.
    \If{$q_F=0$}
        \State \Return $\emptyset$
    \EndIf
    \State Substitute the numerical parameter values into the dimensionless system and integrate $d\mathbf{x}/dt=\tilde{S}\tilde{V}(\mathbf{x})$ from $\mathbf{x}_0$ to the end of the selected time window.
    \State Compute $m_i^-,m_i^+$ and $\delta_i$ from \eqref{eq:dimensionless-window-range}--\eqref{eq:magnitude-deviation-priority}.
    \State Sort $C$ by non-increasing $\delta_i$, resolving ties by the state index.
    \State $E\gets\emptyset$.
    \For{$i$ in the resulting order}
        \If{$\operatorname{rank} (L^F_{[:,E\cup\set{i}]}) > \operatorname{rank}(L^F_{[:,E]})$}
            \State $E\gets E\cup\set{i}$.
        \EndIf
        \If{$|E|=q_F$}
            \State \textbf{break}
        \EndIf
    \EndFor
    \State \Return $E$
    \end{algorithmic}
    \end{algorithm}    
\begin{theorem}[Optimality of magnitude-based preprocessing]\label{thm:bottleneck}
Let $\mathcal{B}$ denote the family of feasible eliminated sets, as in \eqref{eq:feasible-bases}, and let $E_{\mathrm{mag}}$ be the output of \Cref{alg:magnitude}. For every $\theta\geq 0$ and every $E\in\mathcal{B}$,
\begin{equation}
    \left|\set{i\in C\setminus E_{\mathrm{mag}}\mid \delta_i>\theta}\right|\leq\left|\set{i\in C\setminus E\mid \delta_i>\theta}\right|. \label{eq:levelwise}
\end{equation}
In particular, $E_{\mathrm{mag}}$ minimises $D(E)=\max\limits_{i\in\mathcal{I}\setminus E}\delta_i$ over $E\in\mathcal{B}$.
\end{theorem}
\begin{proof}
Letting $U_\theta=\set{i\in C\mid \delta_i>\theta}$, the scan in \Cref{alg:magnitude} considers indices of $U_\theta$ before those outside it, and either processes all of $U_\theta$ or attains rank $q_F$ within it, accepting a column precisely when it increases the rank, so that $E_{\mathrm{mag}}\cap U_\theta$ is a maximal independent subset of $U_\theta$ and $|E_{\mathrm{mag}}\cap U_\theta|=\operatorname{rank}(L^F_{[:,U_\theta]})$. For any $E\in\mathcal{B}$, the set $E\cap U_\theta$ is independent, so $|E\cap U_\theta|\leq\operatorname{rank}(L^F_{[:,U_\theta]})$, and hence subtracting both from $|U_\theta|$ gives \eqref{eq:levelwise}. Taking $\theta=D(E)$ for an arbitrary $E\in\mathcal{B}$, the right-hand side of \eqref{eq:levelwise} vanishes, so every retained eliminable coordinate of $E_{\mathrm{mag}}$ has deviation at most $D(E)$, while the same bound holds for the forced coordinates because they are retained by every chart, giving $D(E_{\mathrm{mag}})\leq D(E)$.
\end{proof}
\Cref{thm:bottleneck} shows the order-optimality of the greedy basis \cite{Gale1968}, with this greedy choice minimising $D(E)=\max_{i\in\mathcal{I}\setminus E}\delta_i$ over all feasible eliminated sets, noting that, as in \cite{CRNNondimpaper}, the extrema $m_i^\pm$ are obtained from the numerical integration, so that optimality is exact relative to this approximation.
\subsection{Monomial-Based Chart Selection\label{sec:monomial-rule}}
To define a primary proxy for the symbolic substitution cost of a candidate reduction, we write each entry in the dimensionless reaction vector as the single monomial associated with its directed mass-action reaction channel,
\begin{equation}
    \tilde{V}_j(\mathbf{x})=\gamma_j\mathbf{x}^{\alpha_j}, \qquad \alpha_j\in\mathbb{N}^n, \label{eq:expanded-reaction-vector}
\end{equation}
where the coefficients $\gamma_j$ may contain dimensionless parameters. For each state, define
\begin{equation}
    w_i:=\left|\set{j\in\set{1,\dots,m}\mid(\alpha_j)_i>0}\right|. \label{eq:substitution-frequency}
\end{equation}
Thus, $w_i$ records the number of reaction monomials that contain $x_i$, irrespective of the exponent with which $x_i$ appears. Since eliminating $x_i$ requires its affine expression to be substituted into each such term, we associate with a feasible eliminated set $E$ the primary cost
\begin{equation}
    Q(E):=\sum_{i\in E} w_i. \label{eq:primary-monomial-cost}
\end{equation}
To resolve the subsequent tie-breaks, write each eliminated coordinate in the affine form
\begin{equation}
    \phi_{E,i}(\mathbf{y})=b_i+\sum_{k=1}^{|R|}a_{ik}y_k, \qquad i\in E,
\end{equation}
and set
\begin{equation}
    \tau_i(E)= \begin{cases} 1,&i\in R,\\ \left|\set{k\in\set{1,\dots,|R|}\mid a_{ik}\neq 0}\right|+\mathbf{1}_{\{b_i\neq 0\}},&i\in E, \end{cases} \label{eq:term-count}
\end{equation}
noting that, here, the coefficient tests are symbolic, so a term is counted unless its coefficient is identically zero. The structural size of the affine reconstruction is then
\begin{equation}
    Q_\phi(E)=\sum_{i\in E}\tau_i(E). \label{eq:reconstruction-cost}
\end{equation}
For a reaction monomial with support $\operatorname{supp}(\alpha_j)=\set{i\mid(\alpha_j)_i>0}$, we define its structural substitution cost as the product of the term counts $\tau_i(E)$ associated with the variables occurring in that monomial. Summing these costs over the reaction vector then gives a proxy for the monomial complexity of the preprocessed system,
\begin{equation}
    Q_V(E)=\sum_{j=1}^m \prod_{i\in\operatorname{supp}(\alpha_j)}\tau_i(E), \label{eq:reaction-expansion-cost}
\end{equation}
where parameter symbols have weight one, repeated powers of the same state contribute only once to the support product, and the empty product is interpreted as one, although the resulting proxy need not equal the number of distinct monomials after expansion and collection.\\~\\
Finally, to resolve any remaining ties, we consider the numerical conditioning of the resulting preprocessed systems. Since $L_E$ is invertible for every feasible set $E$, we define
\begin{equation}
    \kappa(E)=\operatorname{cond}_2(L_E) = \left\lVert L_E \right\rVert_{2}\left\lVert L_E^{-1} \right\rVert_{2}. \label{eq:condition-cost}
\end{equation}
This is the condition number with respect to the induced Euclidean norm, so among otherwise equivalent candidate sets, smaller values of $\kappa(E)$ favour charts for which the linear solve defining the affine reconstruction is less sensitive to numerical perturbations. The chart chosen using monomial-based preprocessing is therefore a feasible set that lexicographically minimises
\begin{equation}
    \mathcal{Q}(E)=\left(Q(E),Q_V(E),Q_\phi(E),\kappa(E)\right). \label{eq:monomial-lexicographic-cost}
\end{equation}
If all four components coincide, the increasing tuple of eliminated state indices is minimised lexicographically, so that the selected chart is determined uniquely. Letting $C=\mathcal{I}\setminus F$ be the eliminable indices, define
\begin{equation}
    \mathcal{B}=\set{E\subseteq C\mid |E|=q_F,\ \operatorname{rank}(L^F_{[:,E]})=q_F}. \label{eq:feasible-bases}
\end{equation}
We see that the family $\mathcal{B}$ is the collection of bases of the linear matroid represented by the columns of $L^F_{[:,C]}$, and minimising the primary cost $Q$ is therefore a minimum-weight basis problem. The following is the classical greedy theorem for matroids \cite{Edmonds1971,Gale1968,Oxley2011}, whose proof we include for completeness.
\begin{theorem}[Minimum-weight basis theorem]\label{thm:minimum-weight-basis}
Order $C$ by non-decreasing $w_i$, resolving equal weights deterministically, and scan the columns in that order, accepting a column whenever it increases the current rank. The resulting index set $E^\star$ belongs to $\mathcal{B}$ and satisfies
\begin{equation}
    Q(E^\star)=\min_{E\in\mathcal{B}}Q(E). \label{eq:greedy-optimum}
\end{equation}
\end{theorem}
\begin{proof}
Let $i_1,\dots,i_{q_F}$ denote the indices accepted by the procedure, in their order of selection, and write $I_k=\set{i_1,\dots,i_k}, \qquad I_0=\emptyset$. Since $L^F_{[:,C]}$ has rank $q_F$, the procedure selects exactly $q_F$ independent columns, and hence $E^\star=I_{q_F}$ belongs to $\mathcal{B}$. Now let $B\in\mathcal{B}$ be arbitrary. Starting from $B_0=B$, we construct inductively a sequence of bases $B_k$ such that $I_k\subseteq B_k$ and $Q(B_k)\leq Q(B_{k-1})$. Suppose that $B_{k-1}$ has already been constructed. If $i_k\in B_{k-1}$, we simply set $B_k=B_{k-1}$ and proceed to the next step. Otherwise, $B_{k-1}\cup\set{i_k}$ contains a unique circuit $Z$ through $i_k$. Since $I_{k-1}\cup\set{i_k}$ is independent by construction, $Z$ is not contained in it, and hence $Z$ contains an index $j\in B_{k-1}\setminus I_{k-1}$, for which $B_k=(B_{k-1}\setminus\set{j})\cup\set{i_k}$ is again a basis.\\~\\
In the latter case, it remains to compare the weights of $i_k$ and $j$. If $j$ had preceded $i_k$ in the prescribed ordering, then it would have been rejected when encountered and would therefore have belonged to the span of the columns accepted before it, all of which lie in $I_{k-1}$. This is impossible because $I_{k-1}\cup\set{j}\subseteq B_{k-1}$ and every subset of a basis is independent. Thus, $j$ cannot precede $i_k$, and the non-decreasing ordering of the weights gives $w_{i_k}\leq w_j$. Replacing $j$ by $i_k$ therefore does not increase the total weight, so $Q(B_k)\leq Q(B_{k-1})$. After $q_F$ steps, the basis $B_{q_F}$ contains $I_{q_F}=E^\star$. Since both sets have cardinality $q_F$, they coincide, and consequently $Q(E^\star)=Q(B_{q_F})\leq Q(B)$. As $B\in\mathcal{B}$ was arbitrary, $E^\star$ is a minimum-weight feasible basis.
\end{proof}
\begin{corollary}\label{cor:exact-monomial-search}
Letting $Q_\ast:=Q(E^\star)$, if all independent subsets of $C$ of size $q_F$ and total weight $Q_\ast$ are enumerated, and the remaining entries of \eqref{eq:monomial-lexicographic-cost} are lexicographically minimised over this family, then any selected minimiser is a global lexicographic minimiser of $\mathcal{Q}$.
\end{corollary}
The priority given to $Q$ reflects tractability, since \Cref{thm:minimum-weight-basis} shows that its minimum is attained greedily, after which only minimum-weight bases need to be examined. It does not imply that $Q_V$ or $Q_\phi$ is minimised over all feasible charts, and a chart with larger $Q$ may have smaller $Q_V$. It is important to note that the enumeration required by \Cref{cor:exact-monomial-search} need not be carried out naively, as once the candidates have been ordered by non-decreasing $w_i$, the sum of the next required weights supplies a lower bound for every branch, which may therefore be discarded whenever that bound exceeds $Q_\ast$, whenever too few columns remain, or whenever the columns already selected are dependent. Consequently, only independent subsets of cardinality $q_F$ and total weight $Q_\ast$ survive to the final stage, at which the more expensive symbolic reconstruction and substitution costs $Q_V$ and $Q_\phi$ are evaluated. The number of minimum-weight bases can nevertheless grow combinatorially, for instance as $\binom{|C|}{q_F}$ when all weights coincide and every $q_F$-element subset of $C$ is independent. Writing $M$ for the linear matroid represented by the columns of $L^F_{[:,C]}$, $\omega_1<\dots<\omega_s$ for the distinct weights, $W_0=\emptyset$ and $W_k=\set{i\in C\mid w_i\leq\omega_k}$, a basis has minimum weight if and only if it meets each $W_k$ in a maximal independent subset of $W_k$. Equivalently, the minimum-weight bases are the bases of the direct sum of the minors $(M|W_k)/W_{k-1}$ \cite{Oxley2011}, so that their number is the product of the numbers of bases of these minors.
\begin{remark}
Since the weights $w_i$ depend only on the reaction vector and the state labels, while both feasibility and the associated affine reconstruction depend only on the row space of $L^F$, \Cref{prop:row-basis-invariance} implies that the lexicographic minimisation of $\left(Q(E),Q_V(E),Q_\phi(E)\right)$ is invariant under invertible row operations on $L^F$. The conditioning tie-break $\kappa(E)$, by contrast, is attached to the chosen row basis and need not be invariant under a general non-orthogonal change of basis. Computing $\kappa$ after orthonormalising the rows of $L^F$ would remove this dependence, since $\operatorname{cond}_2(UL_E)=\operatorname{cond}_2(L_E)$ for every orthogonal matrix $U$. When $q_F<q$, however, choosing a different set of independent rows of $L$ need not preserve the full row space of $L^F$, even though their restrictions to $C$ span the same space and therefore give the same feasible eliminated sets. The corresponding reconstruction maps agree on the original compatibility class but may differ away from its residual constraints, so $Q_V$, $Q_\phi$, $\kappa$, and hence $E_{\mathrm{mon}}$, may depend on the prescribed row selection.
\end{remark}
\begin{algorithm}[H]
\caption{Monomial-based chart selection \label{alg:monomial}}
\begin{algorithmic}[1]
\Require A non-dimensionalised CRN $(\tilde{S},\tilde{V})$, numerical values for its dimensionless parameters, dimensionless initial data $\mathbf{x}_0$, and a forced-retained set $F$.
\State Set $\mathcal{I}=\set{1,\dots,n}$ and $C=\mathcal{I}\setminus F$.
\State Compute, using a fixed deterministic convention, a full-row-rank matrix $L$ whose rows form a basis of $\ker(\tilde{S}^{\intercal})$.
\State Compute $q_F=\operatorname{rank}(L_{[:,C]})$ and choose the lexicographically first set of $q_F$ row indices of $L$ for which the corresponding restrictions to $C$ are independent to form $L^F$.
\If{$q_F=0$}
    \State \Return $\emptyset$
\EndIf
\State Set $\mathbf{c}^F=L^F\mathbf{x}_0$.
\State Write each entry of $\tilde{V}$ in the form \eqref{eq:expanded-reaction-vector}.
\State Compute the substitution frequencies $w_i$ from \eqref{eq:substitution-frequency}.
\State Sort candidates by non-decreasing $w_i$, resolving ties by a fixed deterministic ordering.
\State Apply the greedy independent-column scan to obtain $Q_\ast$.
\State Enumerate, by rank- and weight-pruned depth-first search, all $E\in\mathcal{B}$ with $Q(E)=Q_\ast$.
\For{each enumerated $E$}
    \State Solve \eqref{eq:conservation-blocks} exactly and compute $\tau_i(E)$.
    \State Evaluate $Q_V(E)$, $Q_\phi(E)$, and $\kappa(E)$.
\EndFor
\State \Return a lexicographic minimiser of \eqref{eq:monomial-lexicographic-cost}, resolving any remaining tie by the increasing tuple of eliminated state indices.
\end{algorithmic}
\end{algorithm}
\subsection{The CRNPreprocessor Python Package}
The dimensionless input is obtained with CRNNondim \cite{CRNNondimpaper}, using either Laurent or polynomial bases, and starting from $\tilde{S}$, $\tilde{V}$, and the dimensionless initial condition, the constructions in \Cref{sec:magnitude-rule} and \Cref{sec:monomial-rule} result in the following preprocessing procedure.
\begin{algorithm}[H]
\caption{CRN preprocessing \label{alg:full-reduction}}
\begin{algorithmic}[1]
\Require A non-dimensionalised CRN $(\tilde{S},\tilde{V})$, numerical values for its dimensionless parameters, dimensionless initial data $\mathbf{x}_0$, a forced-retained set $F$, a chart rule, and, when the magnitude-based rule is selected, a time window.
\State Compute, using a fixed deterministic convention, a full-row-rank $L$ satisfying $L\tilde{S}=0$ and $\mathbf{c}=L\mathbf{x}_0$.
\State Set $C=\mathcal{I}\setminus F$, compute $q_F=\operatorname{rank}(L_{[:,C]})$, choose the lexicographically first set of $q_F$ row indices of $L$ for which the corresponding restrictions to $C$ are independent to form $L^F$, and set $\mathbf{c}^F=L^F\mathbf{x}_0$.
\State Select $E$ using the prescribed chart rule, applying \Cref{alg:magnitude} over the selected time window or \Cref{alg:monomial}, as appropriate.
\State Put $R=\mathcal{I}\setminus E$ and solve $\mathbf{x}_E=L_E^{-1}(\mathbf{c}^F-L_{R}\mathbf{x}_{R})$.
\State Form $\hat{S}=P_{R}\tilde{S}$ and $\hat{V}=\tilde{V}\circ\Phi_E$.
\State \Return the retained coordinates, reconstruction map, and $d\mathbf{y}/dt=\hat{S}\hat{V}(\mathbf{y})$.
\end{algorithmic}
\end{algorithm}
In particular, ranks and feasibility are determined symbolically, that is, generically over the field of rational functions in the dimensionless groups, before numerical parameter substitution, while the specified dimensionless initial data are used to form the conservation constants. Numerical parameter values are used for trajectories and conditioning, and their substitution requires the chosen reconstruction to remain defined and its elimination matrix to remain nonsingular.\\~\\
We have implemented \Cref{alg:full-reduction} in the open-source Python package CRNPreprocessor, which is available on PyPI and at \url{https://github.com/georgio-hawi/crnpreprocessor}, using SymPy for symbolic computer algebra \cite{Meurer2017}, NumPy for numerical linear algebra and array operations \cite{Harris2020}, and SciPy's Radau integrator in the examples in \Cref{examplessection} for numerically integrating the CRNs \cite{Virtanen2020}, since this implicit Runge-Kutta method is specifically well-suited to stiff systems such as CRNs \cite{Hairer1996, Hairer1999}. Given a mass-action CRN, CRNPreprocessor automates non-dimensionalisation, via CRNNondim \cite{CRNNondimpaper}, and conservation-law reduction, producing a comprehensive LaTeX report together with Python code for simulating both the full and preprocessed models.
\section{Biochemical Examples\label{examplessection}}
In this section, we provide two worked examples that illustrate how CRNPreprocessor applies the theory and algorithms developed in \Cref{setupsection} and \Cref{algosection} to preprocess biological CRNs, sourced from curated BioModels entries \cite{BioModels2020}. In both examples, magnitude-based preprocessing uses the same time window as the non-dimensionalisation.
\numberwithin{equation}{subsection}
\subsection{BIOMD0000000692: Ras GTP hydrolysis by neurofibromin}
\label{sec:model-0692}
Neurofibromin, encoded by the tumour-suppressor gene NF1, is a Ras GTPase-activating protein (Ras-GAP) that promotes conversion of Ras from its active GTP-bound state to its inactive GDP-bound state, thereby limiting Ras-dependent signalling involved in cell growth and proliferation \cite{Martin1990}. Resolving the individual steps of neurofibromin-catalysed GTP hydrolysis provides a mechanistic framework for studying how NF1 controls the strength and duration of Ras signalling \cite{Phillips2003}.
\subsubsection{Model Species}
\begin{table}[H]
\centering
\small
\resizeboxalt{\textwidth}{!}{$
\begin{tabular}{|l|l|}\hline
\textbf{Name} & \textbf{Description} \\ \hline
$\mathrm{NF1}$ & Neurofibromin \\
$\mathrm{Pi}$ & Inorganic phosphate \\
$\mathrm{RasGDP}$ & Inactive Ras protein \\
$\mathrm{RasGDP\_NF1}$ & RasGDP-NF1 complex \\
$\mathrm{RasGDP\_minus\_NF1\_Pi}$ & RasGDP-NF1-Pi complex \\
$\mathrm{RasGTP}$ & Active Ras protein \\
$\mathrm{RasGTP\_minus\_NF1}$ & RasGTP-NF1 complex \\
$\mathrm{RasGTP\_minus\_NF1\_star\_}$ & Isomerised RasGTP-NF1 complex \\
\hline\end{tabular}$}
\caption{Species in the BIOMD0000000692 system.}
\label{m0692:common:tab:biomd0000000692_species}
\end{table}
\subsubsection{Chemical Reactions}
\begin{align}
\mathrm{RasGTP\_minus\_NF1\_star\_} & \underset{k_{-1}}{\stackrel{k_{1}}{\rightleftharpoons}} \mathrm{RasGDP\_minus\_NF1\_Pi}, \label{m0692:common:eq:biomd00000006921} \\
\mathrm{RasGDP\_minus\_NF1\_Pi} & \underset{k_{-2}}{\stackrel{k_{2}}{\rightleftharpoons}} \mathrm{Pi} + \mathrm{RasGDP\_NF1}, \\
\mathrm{RasGTP\_minus\_NF1} & \underset{k_{-3}}{\stackrel{k_{3}}{\rightleftharpoons}} \mathrm{RasGTP\_minus\_NF1\_star\_}, \\
\mathrm{RasGDP\_NF1} & \underset{k_{-4}}{\stackrel{k_{4}}{\rightleftharpoons}} \mathrm{NF1} + \mathrm{RasGDP}, \\*
\mathrm{NF1} + \mathrm{RasGTP} & \underset{k_{-5}}{\stackrel{k_{5}}{\rightleftharpoons}} \mathrm{RasGTP\_minus\_NF1}. \label{m0692:common:eq:biomd00000006925}
\end{align}
\subsubsection{Typical Parameter Values}
\begin{table}[H]
\centering
\resizeboxalt{\textwidth}{!}{$
\begin{tabular}{|c|c|c||c|c|c||c|c|c|}
\hline
\textbf{Rate} & \textbf{Value} & \textbf{Unit} & \textbf{Rate} & \textbf{Value} & \textbf{Unit} & \textbf{Rate} & \textbf{Value} & \textbf{Unit} \\ \hline
$k_{1}$ & $19.5$ & $\mathrm{sec^{-1}}$ & $k_{-1}$ & $2.2 \times 10^{-1}$ & $\mathrm{sec^{-1}}$ & $k_{2}$ & $40$ & $\mathrm{sec^{-1}}$ \\
$k_{-2}$ & $1.08 \times 10^{-4}$ & $\mathrm{(\mu M)^{-1}\,sec^{-1}}$ & $k_{3}$ & $418$ & $\mathrm{sec^{-1}}$ & $k_{-3}$ & $5.5$ & $\mathrm{sec^{-1}}$ \\
$k_{4}$ & $46.5$ & $\mathrm{sec^{-1}}$ & $k_{-4}$ & $1.2$ & $\mathrm{(\mu M)^{-1}\,sec^{-1}}$ & $k_{5}$ & $1.2$ & $\mathrm{(\mu M)^{-1}\,sec^{-1}}$ \\
$k_{-5}$ & $6.36$ & $\mathrm{sec^{-1}}$ &  &  &  &  &  &  \\
\hline\end{tabular}$}
\caption{Kinetic rate constants for the BIOMD0000000692 system.\label{m0692:common:tab:biomd0000000692_params}}
\end{table}
\subsubsection{Typical Initial Conditions}
\begin{table}[H]
\centering
\resizeboxalt{\textwidth}{!}{$
\begin{tabular}{|c|l|c|c||c|l|c|c|}\hline
\textbf{Var} & \textbf{Species} & \shortstack{\textbf{Initial} \\\textbf{Condition}} & \textbf{Unit} & \textbf{Var} & \textbf{Species} & \shortstack{\textbf{Initial} \\\textbf{Condition}} & \textbf{Unit} \\ \hline
$X_1$ & $[\mathrm{NF1}]$ & $10$ & $\mathrm{\mu M}$ &
$X_2$ & $[\mathrm{Pi}]$ & $1$ & $\mathrm{\mu M}$ \\
$X_3$ & $[\mathrm{RasGDP}]$ & $0$ & $\mathrm{\mu M}$ &
$X_4$ & $[\mathrm{RasGDP\_NF1}]$ & $0$ & $\mathrm{\mu M}$ \\
$X_5$ & $[\mathrm{RasGDP\_minus\_NF1\_Pi}]$ & $0$ & $\mathrm{\mu M}$ &
$X_6$ & $[\mathrm{RasGTP}]$ & $1$ & $\mathrm{\mu M}$ \\
$X_7$ & $[\mathrm{RasGTP\_minus\_NF1}]$ & $0$ & $\mathrm{\mu M}$ &
$X_8$ & $[\mathrm{RasGTP\_minus\_NF1\_star\_}]$ & $0$ & $\mathrm{\mu M}$ \\ \hline
\end{tabular}
$}
\caption{Initial conditions for the BIOMD0000000692 system.\label{m0692:common:tab:biomd0000000692_initcond}}
\end{table}
\subsubsection{Mathematical Model}
The law of mass action expresses the BIOMD0000000692 system as a system of ODEs.
We write $\mathbf{X} \in \mathbb{R}^{8}_{ \geq 0}$ as the species vector, where $n=8$, and, for convenience, we let $\mathbf{X} = \left(X_i\right)_{i\in\mathcal{I}}$, where $\mathcal{I}=\set{1, \dots, 8}$, so that $X_1:=[\mathrm{NF1}]$, for instance. We use the initial conditions of $X_{1}(0) = [\mathrm{NF1}]_0$, $X_{2}(0) = [\mathrm{Pi}]_0$, $X_{6}(0) = [\mathrm{RasGTP}]_0$, and all other quantities initially zero. Consequently, \eqref{m0692:common:eq:biomd00000006921}--\eqref{m0692:common:eq:biomd00000006925} can be expressed as
\begin{align}
\frac{d\mathbf{X}}{dT} &= \underbrace{\begin{bmatrix}
0 & 0 & 0 & 0 & 0 & 0 & 1 &- 1 &- 1 & 1 \\
0 & 0 & 1 &- 1 & 0 & 0 & 0 & 0 & 0 & 0 \\
0 & 0 & 0 & 0 & 0 & 0 & 1 &- 1 & 0 & 0 \\
0 & 0 & 1 &- 1 & 0 & 0 &- 1 & 1 & 0 & 0 \\
1 &- 1 &- 1 & 1 & 0 & 0 & 0 & 0 & 0 & 0 \\
0 & 0 & 0 & 0 & 0 & 0 & 0 & 0 &- 1 & 1 \\
0 & 0 & 0 & 0 &- 1 & 1 & 0 & 0 & 1 &- 1 \\
-1 & 1 & 0 & 0 & 1 &- 1 & 0 & 0 & 0 & 0
\end{bmatrix}}_{S}\underbrace{\begin{bmatrix}
k_{1}X_{8} \\
k_{-1}X_{5} \\
k_{2}X_{5} \\
k_{-2}X_{2}X_{4} \\
k_{3}X_{7} \\
k_{-3}X_{8} \\
k_{4}X_{4} \\
k_{-4}X_{1}X_{3} \\
k_{5}X_{1}X_{6} \\
k_{-5}X_{7}
\end{bmatrix}}_{V(\mathbf{X})}. \label{m0692:common:eq:biomd0000000692dim}
\intertext{Equivalently, \eqref{m0692:common:eq:biomd0000000692dim} is the system}
\frac{dX_{1}}{dT} &= \fitRHS{k_{4}X_{4} -k_{-4}X_{1}X_{3} -k_{5}X_{1}X_{6} + k_{-5}X_{7}}, \\
\frac{dX_{2}}{dT} &= \fitRHS{k_{2}X_{5} -k_{-2}X_{2}X_{4}}, \\
\frac{dX_{3}}{dT} &= \fitRHS{k_{4}X_{4} -k_{-4}X_{1}X_{3}}, \\
\frac{dX_{4}}{dT} &= \fitRHS{k_{2}X_{5} -k_{-2}X_{2}X_{4} -k_{4}X_{4} + k_{-4}X_{1}X_{3}}, \\
\frac{dX_{5}}{dT} &= \fitRHS{k_{1}X_{8} -k_{-1}X_{5} -k_{2}X_{5} + k_{-2}X_{2}X_{4}}, \\
\frac{dX_{6}}{dT} &= \fitRHS{-k_{5}X_{1}X_{6} + k_{-5}X_{7}}, \\
\frac{dX_{7}}{dT} &= \fitRHS{-k_{3}X_{7} + k_{-3}X_{8} + k_{5}X_{1}X_{6} -k_{-5}X_{7}}, \\
\frac{dX_{8}}{dT} &= \fitRHS{-k_{1}X_{8} + k_{-1}X_{5} + k_{3}X_{7} -k_{-3}X_{8}}.
\end{align}

\subsubsection{Non-dimensionalisation}
Using CRNNondim \cite{CRNNondimpaper} over the time window $[T_\mathrm{min}, T_\mathrm{max}]$, where $T_\mathrm{min}=0.1\mathrm{~sec}$ and $T_\mathrm{max}=0.6\mathrm{~sec}$, the optimal choice of non-dimensionalisation is the same when Laurent or polynomial bases are used and is given by $\mathcal{K}= \operatorname{diag}$($[\mathrm{NF1}]_0$, $[\mathrm{Pi}]_0$, $[\mathrm{RasGTP}]_0$, $[\mathrm{RasGTP}]_0$, $[\mathrm{RasGTP}]_0$, $[\mathrm{RasGTP}]_0$, $[\mathrm{RasGTP}]_0$, $[\mathrm{RasGTP}]_0$), with $K_T = 1/k_{2}$. Substituting \eqref{Tscaling} and \eqref{Xscaling} into \eqref{m0692:common:eq:biomd0000000692dim} leads to the non-dimensionalised system
\begin{equation}
\frac{d\mathbf{x}}{dt} = \underbrace{\begin{bmatrix}
  0 & 0 & 0 & 0 & 0 & 0 & g_{10} &- g_{10} &- g_{10} & g_{10} \\
  0 & 0 & g_{11} &- g_{11} & 0 & 0 & 0 & 0 & 0 & 0 \\
  0 & 0 & 0 & 0 & 0 & 0 & 1 &- 1 & 0 & 0 \\
  0 & 0 & 1 &- 1 & 0 & 0 &- 1 & 1 & 0 & 0 \\
  1 &- 1 &- 1 & 1 & 0 & 0 & 0 & 0 & 0 & 0 \\
  0 & 0 & 0 & 0 & 0 & 0 & 0 & 0 &- 1 & 1 \\
  0 & 0 & 0 & 0 &- 1 & 1 & 0 & 0 & 1 &- 1 \\
  -1 & 1 & 0 & 0 & 1 &- 1 & 0 & 0 & 0 & 0 \\
\end{bmatrix}}_{\tilde{S}}
\underbrace{\begin{bmatrix}
    g_{1} x_{8} \\
    g_{2} x_{5} \\
    x_{5} \\
    g_{3} x_{2} x_{4} \\
    g_{4} x_{7} \\
    g_{5} x_{8} \\
    g_{6} x_{4} \\
    g_{7} x_{1} x_{3} \\
    g_{8} x_{1} x_{6} \\
    g_{9} x_{7}
\end{bmatrix}}_{\tilde{V}(\mathbf{x})},
\label{m0692:common:da:eq:biomd0000000692nondim}
\end{equation}

\begin{figure}[!tbp]
\centering
\includegraphics[width=0.9\textwidth]{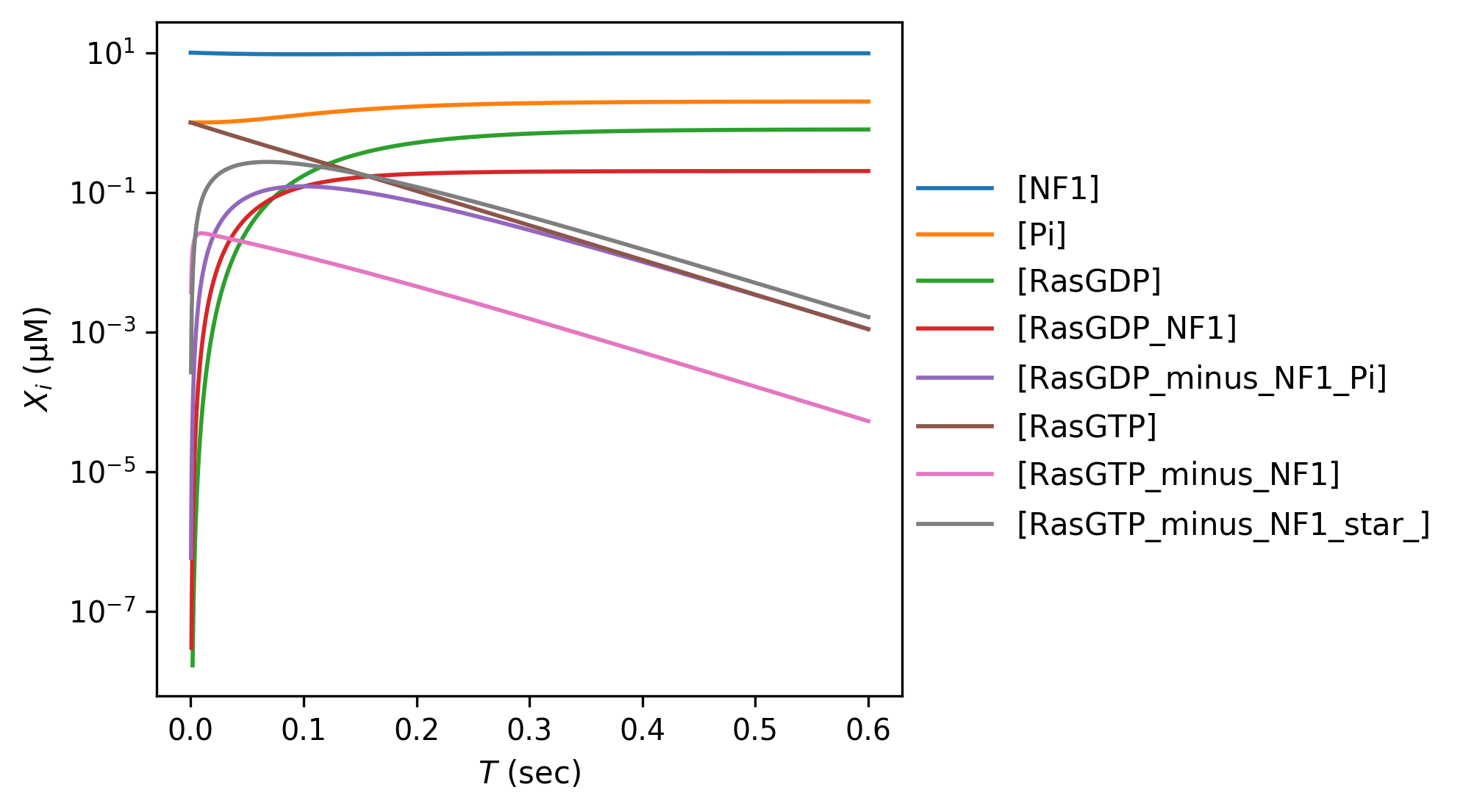}
\caption{Plotted trajectories for the dimensional BIOMD0000000692 model.}
\label{fig:BIOMD0000000692:full-trajectories}
\end{figure}
where
\begin{equation}
\resizeboxalt{\textwidth}{!}{$
   \begin{aligned}
  g_{1} &= \frac{k_{1}}{k_{2}}, & g_{2} &= \frac{k_{-1}}{k_{2}}, & g_{3} &= \frac{k_{-2}[\mathrm{Pi}]_0}{k_{2}}, & g_{4} &= \frac{k_{3}}{k_{2}}, \\[4pt]
  g_{5} &= \frac{k_{-3}}{k_{2}}, & g_{6} &= \frac{k_{4}}{k_{2}}, & g_{7} &= \frac{k_{-4}[\mathrm{NF1}]_0}{k_{2}}, & g_{8} &= \frac{k_{5}[\mathrm{NF1}]_0}{k_{2}}, \\[4pt]
  g_{9} &= \frac{k_{-5}}{k_{2}}, & g_{10} &= \frac{[\mathrm{RasGTP}]_0}{[\mathrm{NF1}]_0}, & g_{11} &= \frac{[\mathrm{RasGTP}]_0}{[\mathrm{Pi}]_0}.
   \end{aligned}
$}
\end{equation}
\begin{table}[H]
\centering
\resizeboxalt{\textwidth}{!}{$
\begin{tabular}{|c|c||c|c||c|c||c|c|}
\hline
\textbf{Param} & \textbf{Value} & \textbf{Param} & \textbf{Value} & \textbf{Param} & \textbf{Value} & \textbf{Param} & \textbf{Value} \\ \hline
$g_{1}$ & $4.88 \times 10^{-1}$ & $g_{2}$ & $5.5 \times 10^{-3}$ & $g_{3}$ & $2.7 \times 10^{-6}$ & $g_{4}$ & $10.4$ \\
$g_{5}$ & $1.38 \times 10^{-1}$ & $g_{6}$ & $1.16$ & $g_{7}$ & $3 \times 10^{-1}$ & $g_{8}$ & $3 \times 10^{-1}$ \\
$g_{9}$ & $1.59 \times 10^{-1}$ & $g_{10}$ & $10^{-1}$ & $g_{11}$ & $1$ & & \\
\hline\end{tabular}
$}
\caption{Typical parameters for the non-dimensional BIOMD0000000692 system.}
\end{table}

Applying the theory of \Cref{conslawtheory} to \eqref{m0692:common:da:eq:biomd0000000692nondim}, we have that
\begin{equation}
    \fitRHS{L = \begin{bmatrix}
0 &- g_{11}^{-1} & 1 & 1 & 0 & 0 & 0 & 0 \\
- g_{10}^{-1} & 0 & 1 & 0 & 0 & 1 & 0 & 0 \\
g_{10}^{-1} & g_{11}^{-1} &- 1 & 0 & 1 & 0 & 1 & 1
\end{bmatrix}}.
\end{equation}
We thus identify 3 linearly independent left nullvectors of $\tilde{S}$, corresponding to the following 3 conserved dimensionless quantities:
\begin{align}
    \ell_{1} &= \fitRHS{\left(0, - g_{11}^{-1}, 1, 1, 0, 0, 0, 0\right)^\intercal \implies - g_{11}^{-1} x_{2} + x_{3} + x_{4} = - g_{11}^{-1}}, \label{m0692:common:con:eq:biomd0000000692conslaw1} \\
    \ell_{2} &= \fitRHS{\left(- g_{10}^{-1}, 0, 1, 0, 0, 1, 0, 0\right)^\intercal \implies - g_{10}^{-1} x_{1} + x_{3} + x_{6} = 1 - g_{10}^{-1}}, \label{m0692:common:con:eq:biomd0000000692conslaw2} \\
    \ell_{3} &= \fitRHS{\left(g_{10}^{-1}, g_{11}^{-1}, -1, 0, 1, 0, 1, 1\right)^\intercal \implies g_{10}^{-1} x_{1} + g_{11}^{-1} x_{2} - x_{3} + x_{5} + x_{7} + x_{8} = g_{10}^{-1} + g_{11}^{-1}}. \label{m0692:common:con:eq:biomd0000000692conslaw3}
\end{align}
These 3 conservation laws allow us to reduce the original \eqref{m0692:common:da:eq:biomd0000000692nondim} to a 5-dimensional sub-problem restricted to the non-negative stoichiometric compatibility class
\begin{equation}
    \mathcal{A}_{\tilde{S}} = \left\{\mathbf{x}\in\mathbb{R}^n_{\geq 0} \,\middle|\, \sum_{i=1}^n (\ell_j)_i x_i = \sum_{i=1}^n (\ell_j)_i x_i(0), \quad \forall j\in\set{1, \dots, 3} \right\}.
\end{equation}

\paragraph{Magnitude-based Preprocessing}
Using CRNPreprocessor, the optimal choice of retained state variables was found to be $\mathbf{y} = \left(y_i\right)_{i\in\set{1, \dots, 5}}$, where the mapping between $\mathbf{x}$ and $\mathbf{y}$ is explicitly described in \autoref{m0692:dev:mag:tab:biomd0000000692_mapping}, corresponding to $E_{\mathrm{mag}}=\set{4,6,7}$.
\begin{table}[H]
\centering
\resizeboxalt{\textwidth}{!}{$
\begin{tabular}{|c|c|c||c|c|c||c|c|c|}
\hline
\shortstack{\textbf{Corresponding} \\\textbf{Species}} & \shortstack{\textbf{$\mathbf{x}$} \\\textbf{Var}} & \shortstack{\textbf{$\mathbf{y}$} \\\textbf{Var}} & \shortstack{\textbf{Corresponding} \\\textbf{Species}} & \shortstack{\textbf{$\mathbf{x}$} \\\textbf{Var}} & \shortstack{\textbf{$\mathbf{y}$} \\\textbf{Var}} & \shortstack{\textbf{Corresponding} \\\textbf{Species}} & \shortstack{\textbf{$\mathbf{x}$} \\\textbf{Var}} & \shortstack{\textbf{$\mathbf{y}$} \\\textbf{Var}} \\ \hline
$[\mathrm{NF1}]$ & $x_{1}$ & $y_{1}$ & $[\mathrm{Pi}]$ & $x_{2}$ & $y_{2}$ & $[\mathrm{RasGDP}]$ & $x_{3}$ & $y_{3}$ \\
$[\mathrm{RasGDP\_minus\_NF1\_Pi}]$ & $x_{5}$ & $y_{4}$ & $[\mathrm{RasGTP\_minus\_NF1\_star\_}]$ & $x_{8}$ & $y_{5}$ &  &  &  \\ \hline
\end{tabular}
$}
\caption{Mapping between $\mathbf{x}$ and $\mathbf{y}$ variables for the preprocessed BIOMD0000000692 system.\label{m0692:dev:mag:tab:biomd0000000692_mapping}}
\end{table}
\noindent Solving \eqref{m0692:common:con:eq:biomd0000000692conslaw1}--\eqref{m0692:common:con:eq:biomd0000000692conslaw3} globally as a graph over $\mathbf{y}$-coordinate space leads to
\begin{align}
x_{4} = x_{4}(\mathbf{y}) &= \fitRHS{- g_{11}^{-1} + g_{11}^{-1} x_{2} - x_{3}} \label{m0692:dev:mag:biomd0000000692reduction1} \\*
 &= \fitRHS{- g_{11}^{-1} + g_{11}^{-1} y_{2} - y_{3}}, \\[0.5em]
x_{6} = x_{6}(\mathbf{y}) &= \fitRHS{1 - g_{10}^{-1} + g_{10}^{-1} x_{1} - x_{3}} \label{m0692:dev:mag:biomd0000000692reduction2} \\*
 &= \fitRHS{1 - g_{10}^{-1} + g_{10}^{-1} y_{1} - y_{3}}, \\[0.5em]
x_{7} = x_{7}(\mathbf{y}) &= \fitRHS{g_{10}^{-1} + g_{11}^{-1} - g_{10}^{-1} x_{1} - g_{11}^{-1} x_{2} + x_{3} - x_{5} - x_{8}} \label{m0692:dev:mag:biomd0000000692reduction3} \\*
 &= \fitRHS{g_{10}^{-1} + g_{11}^{-1} - g_{10}^{-1} y_{1} - g_{11}^{-1} y_{2} + y_{3} - y_{4} - y_{5}}.
\end{align}
\begingroup
\predisplaypenalty=10000
As such, the corresponding 5-dimensional system is given by
\begin{equation}
\frac{d\mathbf{y}}{dt} =\underbrace{\begin{bmatrix}
0 & 0 & 0 & 0 & 0 & 0 & g_{10} &- g_{10} &- g_{10} & g_{10} \\
0 & 0 & g_{11} &- g_{11} & 0 & 0 & 0 & 0 & 0 & 0 \\
0 & 0 & 0 & 0 & 0 & 0 & 1 &- 1 & 0 & 0 \\
1 &- 1 &- 1 & 1 & 0 & 0 & 0 & 0 & 0 & 0 \\
-1 & 1 & 0 & 0 & 1 &- 1 & 0 & 0 & 0 & 0
\end{bmatrix}}_{\hat{S}}\underbrace{\begin{bmatrix}
g_{1} y_{5} \\
g_{2} y_{4} \\
y_{4} \\
g_{3} y_{2} h_{1}(\mathbf{y}) \\
g_{4} h_{3}(\mathbf{y}) \\
g_{5} y_{5} \\
g_{6} h_{1}(\mathbf{y}) \\
g_{7} y_{1} y_{3} \\
g_{8} y_{1} h_{2}(\mathbf{y}) \\
g_{9} h_{3}(\mathbf{y})
\end{bmatrix}}_{\hat{V}(\mathbf{y})},
\label{m0692:dev:mag:eq:biomd0000000692mathcalV}
\end{equation}
\endgroup
with
\begin{align}
    h_{1}(\mathbf{y}) &:= \fitRHS{- g_{11}^{-1} + g_{11}^{-1} y_{2} - y_{3}}, \\
    h_{2}(\mathbf{y}) &:= \fitRHS{1 - g_{10}^{-1} + g_{10}^{-1} y_{1} - y_{3}}, \\
    h_{3}(\mathbf{y}) &:= \fitRHS{g_{10}^{-1} + g_{11}^{-1} - g_{10}^{-1} y_{1} - g_{11}^{-1} y_{2} + y_{3} - y_{4} - y_{5}}.
\end{align}
Since the columns of $L$ indexed by $5$, $7$ and $8$ coincide, at most one of $x_5$, $x_7$ and $x_8$ can be eliminated. Consequently, although the chart is optimal by \Cref{thm:bottleneck}, the retained variable $y_4=x_5$ still varies over several orders of magnitude in the observation window, illustrating that conservation-law reduction alone cannot balance all retained variables.

\paragraph{Monomial-based Preprocessing}
Using CRNPreprocessor, the optimal choice of retained state variables was found to be $\mathbf{y} = \left(y_i\right)_{i\in\set{1, \dots, 5}}$, where the mapping between $\mathbf{x}$ and $\mathbf{y}$ is explicitly described in \autoref{m0692:common:mon:tab:biomd0000000692_mapping}, corresponding to $E_{\mathrm{mon}}=\set{2,5,6}$. Since columns $5$, $7$ and $8$ of $L$ coincide, the sets $\set{2,5,6}$, $\set{2,6,7}$ and $\set{2,6,8}$ attain the same four values of $Q(E)$, $Q_V$, $Q_\phi$, $\kappa$, with the final index ordering governing the selection.
\begin{table}[H]
\centering
\resizeboxalt{\textwidth}{!}{$
\begin{tabular}{|c|c|c||c|c|c||c|c|c|}
\hline
\shortstack{\textbf{Corresponding} \\\textbf{Species}} & \shortstack{\textbf{$\mathbf{x}$} \\\textbf{Var}} & \shortstack{\textbf{$\mathbf{y}$} \\\textbf{Var}} & \shortstack{\textbf{Corresponding} \\\textbf{Species}} & \shortstack{\textbf{$\mathbf{x}$} \\\textbf{Var}} & \shortstack{\textbf{$\mathbf{y}$} \\\textbf{Var}} & \shortstack{\textbf{Corresponding} \\\textbf{Species}} & \shortstack{\textbf{$\mathbf{x}$} \\\textbf{Var}} & \shortstack{\textbf{$\mathbf{y}$} \\\textbf{Var}} \\ \hline
$[\mathrm{NF1}]$ & $x_{1}$ & $y_{1}$ & $[\mathrm{RasGDP}]$ & $x_{3}$ & $y_{2}$ & $[\mathrm{RasGDP\_NF1}]$ & $x_{4}$ & $y_{3}$ \\
$[\mathrm{RasGTP\_minus\_NF1}]$ & $x_{7}$ & $y_{4}$ & $[\mathrm{RasGTP\_minus\_NF1\_star\_}]$ & $x_{8}$ & $y_{5}$ &  &  &  \\ \hline
\end{tabular}
$}
\caption{Mapping between $\mathbf{x}$ and $\mathbf{y}$ variables for the preprocessed BIOMD0000000692 system.\label{m0692:common:mon:tab:biomd0000000692_mapping}}
\end{table}
\noindent Solving \eqref{m0692:common:con:eq:biomd0000000692conslaw1}--\eqref{m0692:common:con:eq:biomd0000000692conslaw3} globally as a graph over $\mathbf{y}$-coordinate space leads to
\begin{align}
x_{2} = x_{2}(\mathbf{y}) &= \fitRHS{g_{11} \left(g_{11}^{-1} + x_{3} + x_{4} \right)} \label{m0692:common:mon:biomd0000000692reduction1} \\*
 &= \fitRHS{g_{11} \left(g_{11}^{-1} + y_{2} + y_{3} \right)}, \\[0.5em]
x_{5} = x_{5}(\mathbf{y}) &= \fitRHS{g_{10}^{-1} - g_{10}^{-1} x_{1} - x_{4} - x_{7} - x_{8}} \label{m0692:common:mon:biomd0000000692reduction2} \\*
 &= \fitRHS{g_{10}^{-1} - g_{10}^{-1} y_{1} - y_{3} - y_{4} - y_{5}}, \\[0.5em]
x_{6} = x_{6}(\mathbf{y}) &= \fitRHS{1 - g_{10}^{-1} + g_{10}^{-1} x_{1} - x_{3}} \label{m0692:common:mon:biomd0000000692reduction3} \\*
 &= \fitRHS{1 - g_{10}^{-1} + g_{10}^{-1} y_{1} - y_{2}}.
\end{align}
\begingroup
\predisplaypenalty=10000
As such, the corresponding 5-dimensional system is given by
\begin{equation}
\frac{d\mathbf{y}}{dt} =\underbrace{\begin{bmatrix}
0 & 0 & 0 & 0 & 0 & 0 & g_{10} &- g_{10} &- g_{10} & g_{10} \\
0 & 0 & 0 & 0 & 0 & 0 & 1 &- 1 & 0 & 0 \\
0 & 0 & 1 &- 1 & 0 & 0 &- 1 & 1 & 0 & 0 \\
0 & 0 & 0 & 0 &- 1 & 1 & 0 & 0 & 1 &- 1 \\
-1 & 1 & 0 & 0 & 1 &- 1 & 0 & 0 & 0 & 0
\end{bmatrix}}_{\hat{S}}\underbrace{\begin{bmatrix}
g_{1} y_{5} \\
g_{2} h_{2}(\mathbf{y}) \\
h_{2}(\mathbf{y}) \\
g_{3} y_{3} h_{1}(\mathbf{y}) \\
g_{4} y_{4} \\
g_{5} y_{5} \\
g_{6} y_{3} \\
g_{7} y_{1} y_{2} \\
g_{8} y_{1} h_{3}(\mathbf{y}) \\
g_{9} y_{4}
\end{bmatrix}}_{\hat{V}(\mathbf{y})}, 
\label{m0692:common:mon:eq:biomd0000000692mathcalV}
\end{equation}
\endgroup
with
\begin{align}
    h_{1}(\mathbf{y}) &:= \fitRHS{g_{11} \left(g_{11}^{-1} + y_{2} + y_{3} \right)}, \\
    h_{2}(\mathbf{y}) &:= \fitRHS{g_{10}^{-1} - g_{10}^{-1} y_{1} - y_{3} - y_{4} - y_{5}}, \\
    h_{3}(\mathbf{y}) &:= \fitRHS{1 - g_{10}^{-1} + g_{10}^{-1} y_{1} - y_{2}}.
\end{align}
\begin{figure}[!htbp]
\centering
\includegraphics[width=0.95\textwidth]{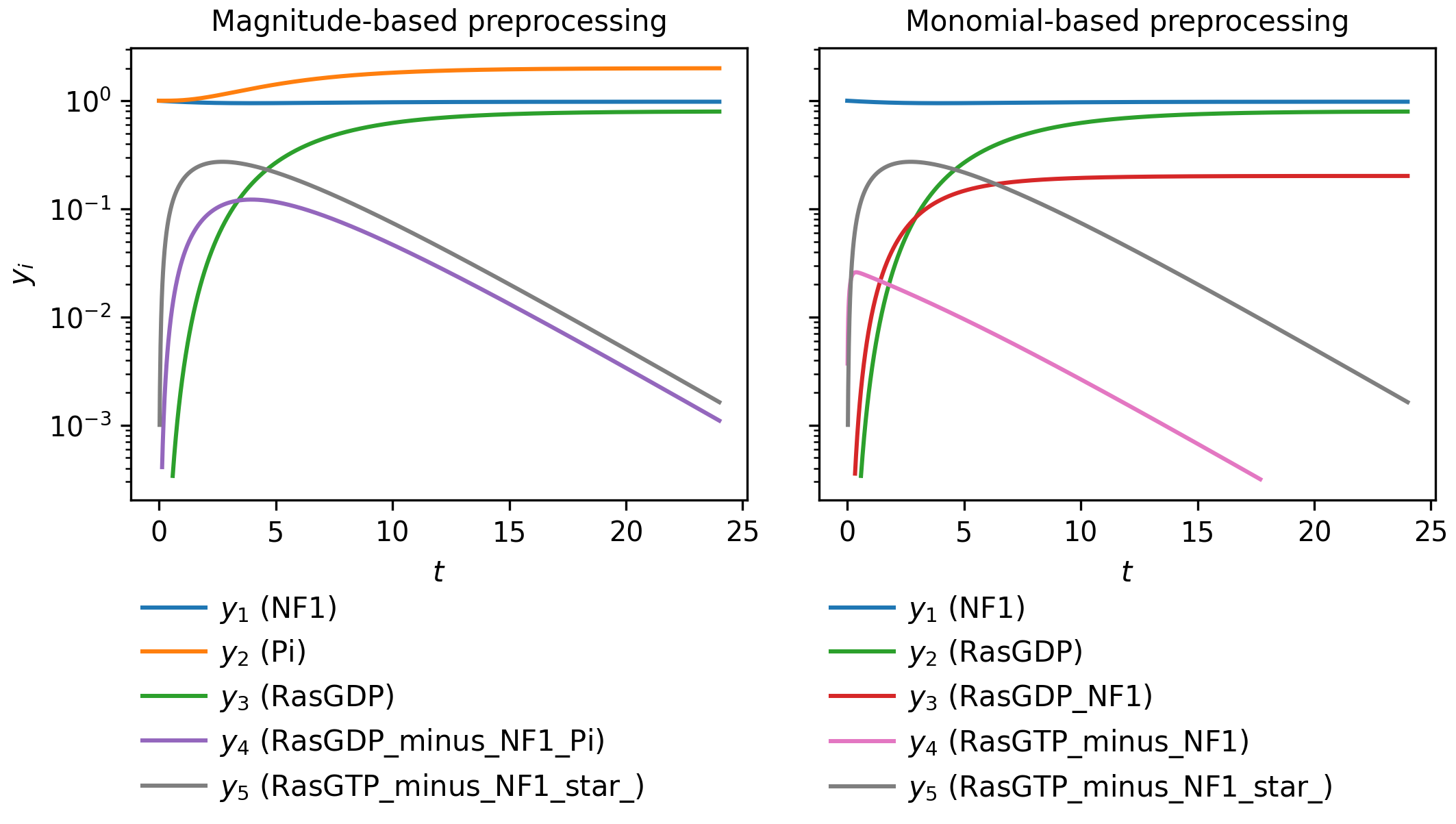}
\caption{Plotted trajectories for the preprocessed BIOMD0000000692 model using magnitude-based (left) and monomial-based (right) preprocessing.}
\label{fig:BIOMD0000000692:laurent-polynomial-preprocessed-trajectories}
\end{figure}
\subsection{BIOMD0000000647: RKIP regulation of ERK signalling}
\label{sec:model-0647}
Raf kinase inhibitory protein (RKIP) is a regulatory protein that binds and inhibits Raf-1, a kinase that initiates signalling through the Raf/MEK/ERK pathway, a central pathway controlling processes such as cell growth, proliferation, and differentiation \cite{Yeung1999, Peyssonnaux2001}. Notably, since RKIP modulates the availability and activity of Raf-1, feedback between ERK-mediated RKIP phosphorylation and RKIP dephosphorylation provides a useful mechanism for studying how negative regulation shapes ERK signalling dynamics \cite{Cho2003}.
\subsubsection{Model Species}
\begin{table}[H]
\centering
\small
\resizeboxalt{\textwidth}{!}{$
\begin{tabular}{|l|l|}\hline
\textbf{Name} & \textbf{Description} \\ \hline
$\mathrm{ERK}$ & Extracellular signal-regulated kinase \\
$\mathrm{ERKPP}$ & Doubly phosphorylated ERK \\
$\mathrm{MEKPP}$ & Doubly phosphorylated MAPK/ERK kinase \\
$\mathrm{MEKPP\_ERK}$ & MEKPP-ERK complex \\
$\mathrm{RKIP}$ & Raf kinase inhibitor protein \\
$\mathrm{RKIPP}$ & Phosphorylated RKIP \\
$\mathrm{RKIPP\_RP}$ & RKIPP-RP complex \\
$\mathrm{RP}$ & RKIP phosphatase \\
$\mathrm{Raf1}$ & Raf-1 kinase \\
$\mathrm{Raf1\_RKIP}$ & Raf-1-RKIP complex \\
$\mathrm{Raf1\_RKIP\_ERKPP}$ & Raf-1-RKIP-ERKPP complex \\
\hline\end{tabular}$}
\caption{Species in the BIOMD0000000647 system.}
\label{m0647:common:tab:biomd0000000647_species}
\end{table}
\subsubsection{Chemical Reactions}
\begin{align}
\mathrm{RKIP} + \mathrm{Raf1} & \underset{k_{-1}}{\stackrel{k_{1}}{\rightleftharpoons}} \mathrm{Raf1\_RKIP}, \label{m0647:common:eq:biomd00000006471} \\
\mathrm{Raf1\_RKIP\_ERKPP} & \xrightarrow{k_{2}} \mathrm{ERK} + \mathrm{RKIPP} + \mathrm{Raf1}, \\
\mathrm{ERKPP} + \mathrm{Raf1\_RKIP} & \underset{k_{-3}}{\stackrel{k_{3}}{\rightleftharpoons}} \mathrm{Raf1\_RKIP\_ERKPP}, \\
\mathrm{MEKPP\_ERK} & \xrightarrow{k_{4}} \mathrm{ERKPP} + \mathrm{MEKPP}, \\
\mathrm{ERK} + \mathrm{MEKPP} & \underset{k_{-5}}{\stackrel{k_{5}}{\rightleftharpoons}} \mathrm{MEKPP\_ERK}, \\
\mathrm{RKIPP\_RP} & \xrightarrow{k_{6}} \mathrm{RKIP} + \mathrm{RP}, \\*
\mathrm{RKIPP} + \mathrm{RP} & \underset{k_{-7}}{\stackrel{k_{7}}{\rightleftharpoons}} \mathrm{RKIPP\_RP}. \label{m0647:common:eq:biomd00000006477}
\end{align}
\subsubsection{Typical Parameter Values}
\begin{table}[H]
\centering
\resizeboxalt{\textwidth}{!}{$
\begin{tabular}{|c|c|c||c|c|c||c|c|c|}
\hline
\textbf{Rate} & \textbf{Value} & \textbf{Unit} & \textbf{Rate} & \textbf{Value} & \textbf{Unit} & \textbf{Rate} & \textbf{Value} & \textbf{Unit} \\ \hline
$k_{1}$ & $5.3 \times 10^{-1}$ & $\mathrm{(\mu M)^{-1}\,sec^{-1}}$ & $k_{-1}$ & $7.2 \times 10^{-3}$ & $\mathrm{sec^{-1}}$ & $k_{2}$ & $3.15 \times 10^{-2}$ & $\mathrm{sec^{-1}}$ \\
$k_{3}$ & $6.25 \times 10^{-1}$ & $\mathrm{(\mu M)^{-1}\,sec^{-1}}$ & $k_{-3}$ & $2.45 \times 10^{-3}$ & $\mathrm{sec^{-1}}$ & $k_{4}$ & $7.1 \times 10^{-2}$ & $\mathrm{sec^{-1}}$ \\
$k_{5}$ & $8 \times 10^{-1}$ & $\mathrm{(\mu M)^{-1}\,sec^{-1}}$ & $k_{-5}$ & $7.5 \times 10^{-3}$ & $\mathrm{sec^{-1}}$ & $k_{6}$ & $8.7 \times 10^{-1}$ & $\mathrm{sec^{-1}}$ \\
$k_{7}$ & $9.2 \times 10^{-1}$ & $\mathrm{(\mu M)^{-1}\,sec^{-1}}$ & $k_{-7}$ & $1.22 \times 10^{-3}$ & $\mathrm{sec^{-1}}$ &  &  &  \\
\hline\end{tabular}$}
\caption{Kinetic rate constants for the BIOMD0000000647 system.\label{m0647:common:tab:biomd0000000647_params}}
\end{table}
\subsubsection{Typical Initial Conditions}
\begin{table}[H]
\centering
\resizeboxalt{\textwidth}{!}{$
\begin{tabular}{|c|l|c|c||c|l|c|c|}\hline
\textbf{Var} & \textbf{Species} & \shortstack{\textbf{Initial} \\\textbf{Condition}} & \textbf{Unit} & \textbf{Var} & \textbf{Species} & \shortstack{\textbf{Initial} \\\textbf{Condition}} & \textbf{Unit} \\ \hline
$X_1$ & $[\mathrm{ERK}]$ & $0$ & $\mathrm{\mu M}$ &
$X_2$ & $[\mathrm{ERKPP}]$ & $2.5$ & $\mathrm{\mu M}$ \\
$X_3$ & $[\mathrm{MEKPP}]$ & $2.5$ & $\mathrm{\mu M}$ &
$X_4$ & $[\mathrm{MEKPP\_ERK}]$ & $0$ & $\mathrm{\mu M}$ \\
$X_5$ & $[\mathrm{RKIP}]$ & $2.5$ & $\mathrm{\mu M}$ &
$X_6$ & $[\mathrm{RKIPP}]$ & $0$ & $\mathrm{\mu M}$ \\
$X_7$ & $[\mathrm{RKIPP\_RP}]$ & $0$ & $\mathrm{\mu M}$ &
$X_8$ & $[\mathrm{RP}]$ & $3$ & $\mathrm{\mu M}$ \\
$X_9$ & $[\mathrm{Raf1}]$ & $2$ & $\mathrm{\mu M}$ &
$X_{10}$ & $[\mathrm{Raf1\_RKIP}]$ & $0$ & $\mathrm{\mu M}$ \\
$X_{11}$ & $[\mathrm{Raf1\_RKIP\_ERKPP}]$ & $0$ & $\mathrm{\mu M}$ &
 &  &  &  \\ \hline
\end{tabular}
$}
\caption{Initial conditions for the BIOMD0000000647 system.\label{m0647:common:tab:biomd0000000647_initcond}}
\end{table}
\subsubsection{Mathematical Model}
The law of mass action expresses the BIOMD0000000647 system as a system of ODEs.
We write $\mathbf{X} \in \mathbb{R}^{11}_{ \geq 0}$ as the species vector, where $n=11$, and, for convenience, we let $\mathbf{X} = \left(X_i\right)_{i\in\mathcal{I}}$, where $\mathcal{I}=\set{1, \dots, 11}$, so that $X_1:=[\mathrm{ERK}]$, for instance. We use the initial conditions of $X_{2}(0) = [\mathrm{ERKPP}]_0$, $X_{3}(0) = [\mathrm{MEKPP}]_0$, $X_{5}(0) = [\mathrm{RKIP}]_0$, $X_{8}(0) = [\mathrm{RP}]_0$, $X_{9}(0) = [\mathrm{Raf1}]_0$, and all other quantities initially zero. Consequently, \eqref{m0647:common:eq:biomd00000006471}--\eqref{m0647:common:eq:biomd00000006477} can be expressed as
\begin{align}
\frac{d\mathbf{X}}{dT} &= \underbrace{\begin{bmatrix}
0 & 0 & 1 & 0 & 0 & 0 &- 1 & 1 & 0 & 0 & 0 \\
0 & 0 & 0 &- 1 & 1 & 1 & 0 & 0 & 0 & 0 & 0 \\
0 & 0 & 0 & 0 & 0 & 1 &- 1 & 1 & 0 & 0 & 0 \\
0 & 0 & 0 & 0 & 0 &- 1 & 1 &- 1 & 0 & 0 & 0 \\
-1 & 1 & 0 & 0 & 0 & 0 & 0 & 0 & 1 & 0 & 0 \\
0 & 0 & 1 & 0 & 0 & 0 & 0 & 0 & 0 &- 1 & 1 \\
0 & 0 & 0 & 0 & 0 & 0 & 0 & 0 &- 1 & 1 &- 1 \\
0 & 0 & 0 & 0 & 0 & 0 & 0 & 0 & 1 &- 1 & 1 \\
-1 & 1 & 1 & 0 & 0 & 0 & 0 & 0 & 0 & 0 & 0 \\
1 &- 1 & 0 &- 1 & 1 & 0 & 0 & 0 & 0 & 0 & 0 \\
0 & 0 &- 1 & 1 &- 1 & 0 & 0 & 0 & 0 & 0 & 0
\end{bmatrix}}_{S}\underbrace{\begin{bmatrix}
k_{1}X_{5}X_{9} \\
k_{-1}X_{10} \\
k_{2}X_{11} \\
k_{3}X_{2}X_{10} \\
k_{-3}X_{11} \\
k_{4}X_{4} \\
k_{5}X_{1}X_{3} \\
k_{-5}X_{4} \\
k_{6}X_{7} \\
k_{7}X_{6}X_{8} \\
k_{-7}X_{7}
\end{bmatrix}}_{V(\mathbf{X})}. \label{m0647:common:eq:biomd0000000647dim}
\intertext{Equivalently, \eqref{m0647:common:eq:biomd0000000647dim} is the system}
\frac{dX_{1}}{dT} &= \fitRHS{k_{2}X_{11} -k_{5}X_{1}X_{3} + k_{-5}X_{4}}, \\
\frac{dX_{2}}{dT} &= \fitRHS{-k_{3}X_{2}X_{10} + k_{-3}X_{11} + k_{4}X_{4}}, \\
\frac{dX_{3}}{dT} &= \fitRHS{k_{4}X_{4} -k_{5}X_{1}X_{3} + k_{-5}X_{4}}, \\
\frac{dX_{4}}{dT} &= \fitRHS{-k_{4}X_{4} + k_{5}X_{1}X_{3} -k_{-5}X_{4}}, \\
\frac{dX_{5}}{dT} &= \fitRHS{-k_{1}X_{5}X_{9} + k_{-1}X_{10} + k_{6}X_{7}}, \\
\frac{dX_{6}}{dT} &= \fitRHS{k_{2}X_{11} -k_{7}X_{6}X_{8} + k_{-7}X_{7}}, \\
\frac{dX_{7}}{dT} &= \fitRHS{-k_{6}X_{7} + k_{7}X_{6}X_{8} -k_{-7}X_{7}}, \\
\frac{dX_{8}}{dT} &= \fitRHS{k_{6}X_{7} -k_{7}X_{6}X_{8} + k_{-7}X_{7}}, \\
\frac{dX_{9}}{dT} &= \fitRHS{-k_{1}X_{5}X_{9} + k_{-1}X_{10} + k_{2}X_{11}}, \\
\frac{dX_{10}}{dT} &= \fitRHS{k_{1}X_{5}X_{9} -k_{-1}X_{10} -k_{3}X_{2}X_{10} + k_{-3}X_{11}}, \\
\frac{dX_{11}}{dT} &= \fitRHS{-k_{2}X_{11} + k_{3}X_{2}X_{10} -k_{-3}X_{11}}.
\end{align}

\subsubsection{Non-dimensionalisation}
Using CRNNondim \cite{CRNNondimpaper} over the time window $[T_\mathrm{min}, T_\mathrm{max}]$, where $T_\mathrm{min}=2\mathrm{~sec}$ and $T_\mathrm{max}=10\mathrm{~sec}$, the optimal choice of non-dimensionalisation is the same when Laurent or polynomial bases are used and is given by $\mathcal{K}= \operatorname{diag}$($[\mathrm{Raf1}]_0$, $[\mathrm{ERKPP}]_0$, $[\mathrm{MEKPP}]_0$, $[\mathrm{Raf1}]_0$, $[\mathrm{RKIP}]_0$, $[\mathrm{Raf1}]_0$, $[\mathrm{Raf1}]_0$, $[\mathrm{RP}]_0$, $[\mathrm{Raf1}]_0$, $[\mathrm{Raf1}]_0$, $[\mathrm{Raf1}]_0$), with $K_T = 1/k_{2}$. Substituting \eqref{Tscaling} and \eqref{Xscaling} into \eqref{m0647:common:eq:biomd0000000647dim} leads to the non-dimensionalised system
\begin{equation}
\frac{d\mathbf{x}}{dt} = \underbrace{\begin{bmatrix}
  0 & 0 & 1 & 0 & 0 & 0 &- 1 & 1 & 0 & 0 & 0 \\
  0 & 0 & 0 &- g_{11} & g_{11} & g_{11} & 0 & 0 & 0 & 0 & 0 \\
  0 & 0 & 0 & 0 & 0 & g_{12} &- g_{12} & g_{12} & 0 & 0 & 0 \\
  0 & 0 & 0 & 0 & 0 &- 1 & 1 &- 1 & 0 & 0 & 0 \\
  - g_{13} & g_{13} & 0 & 0 & 0 & 0 & 0 & 0 & g_{13} & 0 & 0 \\
  0 & 0 & 1 & 0 & 0 & 0 & 0 & 0 & 0 &- 1 & 1 \\
  0 & 0 & 0 & 0 & 0 & 0 & 0 & 0 &- 1 & 1 &- 1 \\
  0 & 0 & 0 & 0 & 0 & 0 & 0 & 0 & g_{14} &- g_{14} & g_{14} \\
  -1 & 1 & 1 & 0 & 0 & 0 & 0 & 0 & 0 & 0 & 0 \\
  1 &- 1 & 0 &- 1 & 1 & 0 & 0 & 0 & 0 & 0 & 0 \\
  0 & 0 &- 1 & 1 &- 1 & 0 & 0 & 0 & 0 & 0 & 0 \\
\end{bmatrix}}_{\tilde{S}}
\underbrace{\begin{bmatrix}
    g_{1} x_{5} x_{9} \\
    g_{2} x_{10} \\
    x_{11} \\
    g_{3} x_{2} x_{10} \\
    g_{4} x_{11} \\
    g_{5} x_{4} \\
    g_{6} x_{1} x_{3} \\
    g_{7} x_{4} \\
    g_{8} x_{7} \\
    g_{9} x_{6} x_{8} \\
    g_{10} x_{7}
\end{bmatrix}}_{\tilde{V}(\mathbf{x})},
\label{m0647:common:da:eq:biomd0000000647nondim}
\end{equation}

\begin{figure}[!tbp]
\centering
\includegraphics[width=0.9\textwidth]{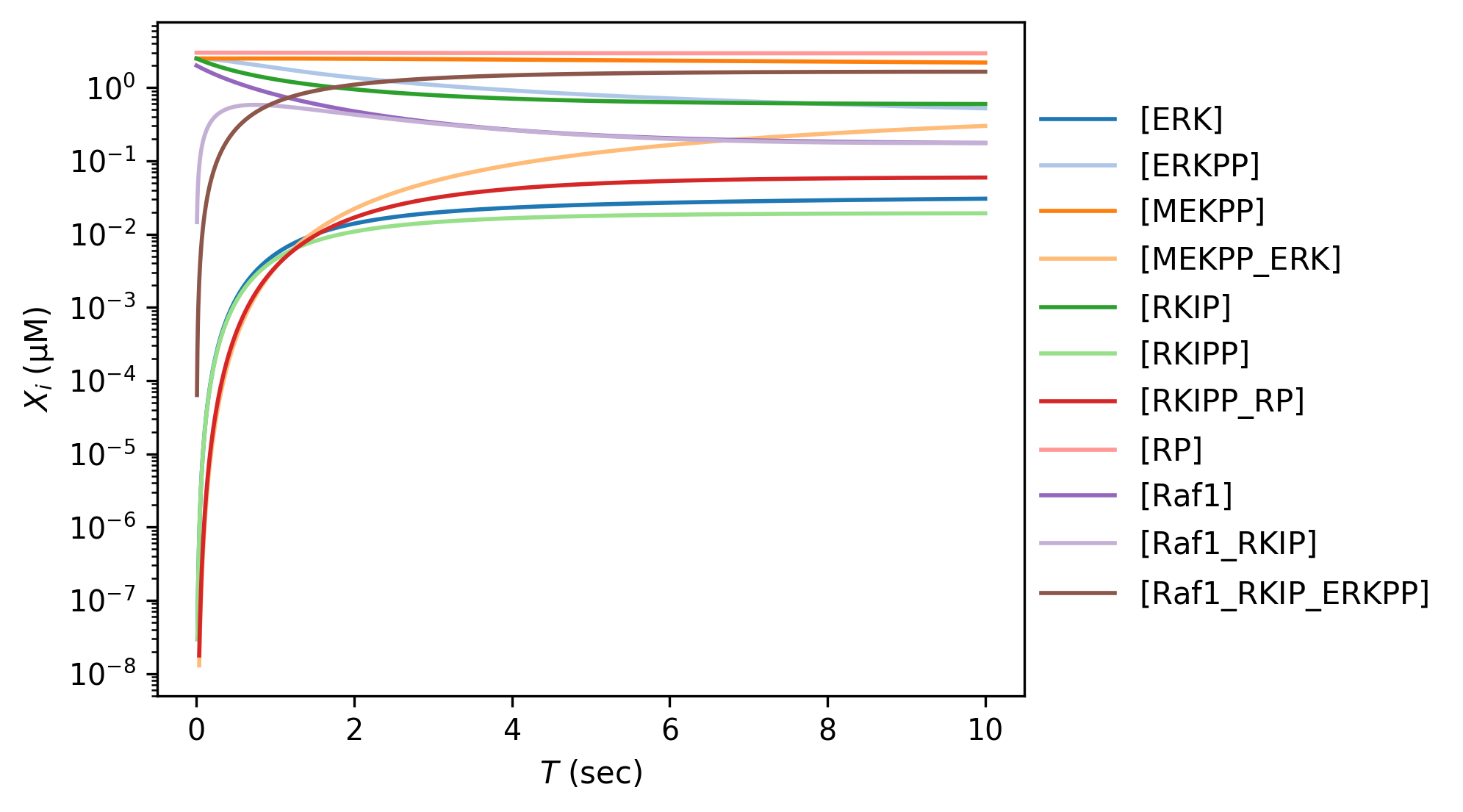}
\caption{Plotted trajectories for the dimensional BIOMD0000000647 model.}
\label{fig:BIOMD0000000647:full-trajectories}
\end{figure}
where
\begin{equation}
\resizeboxalt{\textwidth}{!}{$
   \begin{aligned}
  g_{1} &= \frac{k_{1}[\mathrm{RKIP}]_0}{k_{2}}, & g_{2} &= \frac{k_{-1}}{k_{2}}, & g_{3} &= \frac{k_{3}[\mathrm{ERKPP}]_0}{k_{2}}, & g_{4} &= \frac{k_{-3}}{k_{2}}, \\[4pt]
  g_{5} &= \frac{k_{4}}{k_{2}}, & g_{6} &= \frac{k_{5}[\mathrm{MEKPP}]_0}{k_{2}}, & g_{7} &= \frac{k_{-5}}{k_{2}}, & g_{8} &= \frac{k_{6}}{k_{2}}, \\[4pt]
  g_{9} &= \frac{k_{7}[\mathrm{RP}]_0}{k_{2}}, & g_{10} &= \frac{k_{-7}}{k_{2}}, & g_{11} &= \frac{[\mathrm{Raf1}]_0}{[\mathrm{ERKPP}]_0}, & g_{12} &= \frac{[\mathrm{Raf1}]_0}{[\mathrm{MEKPP}]_0}, \\[4pt]
  g_{13} &= \frac{[\mathrm{Raf1}]_0}{[\mathrm{RKIP}]_0}, & g_{14} &= \frac{[\mathrm{Raf1}]_0}{[\mathrm{RP}]_0}.
   \end{aligned}
$}
\end{equation}
\begin{table}[H]
\centering
\resizeboxalt{\textwidth}{!}{$
\begin{tabular}{|c|c||c|c||c|c||c|c|}
\hline
\textbf{Param} & \textbf{Value} & \textbf{Param} & \textbf{Value} & \textbf{Param} & \textbf{Value} & \textbf{Param} & \textbf{Value} \\ \hline
$g_{1}$ & $42.1$ & $g_{2}$ & $2.29 \times 10^{-1}$ & $g_{3}$ & $49.6$ & $g_{4}$ & $7.78 \times 10^{-2}$ \\
$g_{5}$ & $2.25$ & $g_{6}$ & $63.5$ & $g_{7}$ & $2.38 \times 10^{-1}$ & $g_{8}$ & $27.6$ \\
$g_{9}$ & $87.6$ & $g_{10}$ & $3.87 \times 10^{-2}$ & $g_{11}$ & $8 \times 10^{-1}$ & $g_{12}$ & $8 \times 10^{-1}$ \\
$g_{13}$ & $8 \times 10^{-1}$ & $g_{14}$ & $6.67 \times 10^{-1}$ & &  & & \\
\hline\end{tabular}
$}
\caption{Typical parameters for the non-dimensional BIOMD0000000647 system.}
\end{table}

Applying the theory of \Cref{conslawtheory} to \eqref{m0647:common:da:eq:biomd0000000647nondim}, we have that
\begin{equation}
    \fitRHS{L = \begin{bmatrix}
0 & 0 & g_{12}^{-1} & 1 & 0 & 0 & 0 & 0 & 0 & 0 & 0 \\
0 & 0 & 0 & 0 & 0 & 0 & g_{14} & 1 & 0 & 0 & 0 \\
0 & 0 & 0 & 0 & g_{13}^{-1} & 1 & 1 & 0 &- 1 & 0 & 0 \\
-1 &- g_{11}^{-1} & g_{12}^{-1} & 0 & g_{13}^{-1} & 1 & 1 & 0 & 0 & 1 & 0 \\
1 & g_{11}^{-1} &- g_{12}^{-1} & 0 & 0 & 0 & 0 & 0 & 0 & 0 & 1
\end{bmatrix}}.
\end{equation}
We thus identify 5 linearly independent left nullvectors of $\tilde{S}$, corresponding to the following 5 conserved dimensionless quantities:
\begin{align}
    \ell_{1} &= \fitRHS{\left(0, 0, g_{12}^{-1}, 1, 0, 0, 0, 0, 0, 0, 0\right)^\intercal \implies g_{12}^{-1} x_{3} + x_{4} = g_{12}^{-1}}, \label{m0647:common:con:eq:biomd0000000647conslaw1} \\
    \ell_{2} &= \fitRHS{\left(0, 0, 0, 0, 0, 0, g_{14}, 1, 0, 0, 0\right)^\intercal \implies g_{14} x_{7} + x_{8} = 1}, \label{m0647:common:con:eq:biomd0000000647conslaw2} \\
    \ell_{3} &= \fitRHS{\left(0, 0, 0, 0, g_{13}^{-1}, 1, 1, 0, -1, 0, 0\right)^\intercal \implies g_{13}^{-1} x_{5} + x_{6} + x_{7} - x_{9} = g_{13}^{-1} - 1}, \label{m0647:common:con:eq:biomd0000000647conslaw3} \\
    \begin{split}
    \ell_{4} &= \fitRHS{\left(-1, - g_{11}^{-1}, g_{12}^{-1}, 0, g_{13}^{-1}, 1, 1, 0, 0, 1, 0\right)^\intercal} \\
    &\quad \implies - x_{1} - g_{11}^{-1} x_{2} + g_{12}^{-1} x_{3} + g_{13}^{-1} x_{5} + x_{6} + x_{7} + x_{10} = g_{12}^{-1} + g_{13}^{-1} - g_{11}^{-1},
    \end{split} \label{m0647:common:con:eq:biomd0000000647conslaw4} \\
    \ell_{5} &= \fitRHS{\left(1, g_{11}^{-1}, - g_{12}^{-1}, 0, 0, 0, 0, 0, 0, 0, 1\right)^\intercal \implies x_{1} + g_{11}^{-1} x_{2} - g_{12}^{-1} x_{3} + x_{11} = g_{11}^{-1} - g_{12}^{-1}}. \label{m0647:common:con:eq:biomd0000000647conslaw5}
\end{align}
These 5 conservation laws allow us to reduce the original \eqref{m0647:common:da:eq:biomd0000000647nondim} to a 6-dimensional sub-problem restricted to the non-negative stoichiometric compatibility class
\begin{equation}
    \mathcal{A}_{\tilde{S}} = \left\{\mathbf{x}\in\mathbb{R}^n_{\geq 0} \,\middle|\, \sum_{i=1}^n (\ell_j)_i x_i = \sum_{i=1}^n (\ell_j)_i x_i(0), \quad \forall j\in\set{1, \dots, 5} \right\}.
\end{equation}

\paragraph{Magnitude-based Preprocessing}
Using CRNPreprocessor, the optimal choice of retained state variables was found to be $\mathbf{y} = \left(y_i\right)_{i\in\set{1, \dots, 6}}$, where the mapping between $\mathbf{x}$ and $\mathbf{y}$ is explicitly described in \autoref{m0647:common:mag:tab:biomd0000000647_mapping}, corresponding to $E_{\mathrm{mag}}=\set{1,4,6,7,10}$.
\begin{table}[H]
\centering
\resizeboxalt{\textwidth}{!}{$
\begin{tabular}{|c|c|c||c|c|c||c|c|c|}
\hline
\shortstack{\textbf{Corresponding} \\\textbf{Species}} & \shortstack{\textbf{$\mathbf{x}$} \\\textbf{Var}} & \shortstack{\textbf{$\mathbf{y}$} \\\textbf{Var}} & \shortstack{\textbf{Corresponding} \\\textbf{Species}} & \shortstack{\textbf{$\mathbf{x}$} \\\textbf{Var}} & \shortstack{\textbf{$\mathbf{y}$} \\\textbf{Var}} & \shortstack{\textbf{Corresponding} \\\textbf{Species}} & \shortstack{\textbf{$\mathbf{x}$} \\\textbf{Var}} & \shortstack{\textbf{$\mathbf{y}$} \\\textbf{Var}} \\ \hline
$[\mathrm{ERKPP}]$ & $x_{2}$ & $y_{1}$ & $[\mathrm{MEKPP}]$ & $x_{3}$ & $y_{2}$ & $[\mathrm{RKIP}]$ & $x_{5}$ & $y_{3}$ \\
$[\mathrm{RP}]$ & $x_{8}$ & $y_{4}$ & $[\mathrm{Raf1}]$ & $x_{9}$ & $y_{5}$ & $[\mathrm{Raf1\_RKIP\_ERKPP}]$ & $x_{11}$ & $y_{6}$ \\ \hline
\end{tabular}
$}
\caption{Mapping between $\mathbf{x}$ and $\mathbf{y}$ variables for the preprocessed BIOMD0000000647 system.\label{m0647:common:mag:tab:biomd0000000647_mapping}}
\end{table}
\noindent Solving \eqref{m0647:common:con:eq:biomd0000000647conslaw1}--\eqref{m0647:common:con:eq:biomd0000000647conslaw5} globally as a graph over $\mathbf{y}$-coordinate space leads to
\begin{align}
x_{1} = x_{1}(\mathbf{y}) &= \fitRHS{g_{11}^{-1} - g_{12}^{-1} - g_{11}^{-1} x_{2} + g_{12}^{-1} x_{3} - x_{11}} \label{m0647:common:mag:biomd0000000647reduction1} \\*
 &= \fitRHS{g_{11}^{-1} - g_{12}^{-1} - g_{11}^{-1} y_{1} + g_{12}^{-1} y_{2} - y_{6}}, \\[0.5em]
x_{4} = x_{4}(\mathbf{y}) &= \fitRHS{g_{12}^{-1} \left(1 - x_{3} \right)} \label{m0647:common:mag:biomd0000000647reduction2} \\*
 &= \fitRHS{g_{12}^{-1} \left(1 - y_{2} \right)}, \\[0.5em]
x_{6} = x_{6}(\mathbf{y}) &= \fitRHS{g_{13}^{-1} - 1 - g_{14}^{-1} - g_{13}^{-1} x_{5} + g_{14}^{-1} x_{8} + x_{9}} \label{m0647:common:mag:biomd0000000647reduction3} \\*
 &= \fitRHS{g_{13}^{-1} - 1 - g_{14}^{-1} - g_{13}^{-1} y_{3} + g_{14}^{-1} y_{4} + y_{5}}, \\[0.5em]
x_{7} = x_{7}(\mathbf{y}) &= \fitRHS{g_{14}^{-1} \left(1 - x_{8} \right)} \label{m0647:common:mag:biomd0000000647reduction4} \\*
 &= \fitRHS{g_{14}^{-1} \left(1 - y_{4} \right)}, \\[0.5em]
x_{10} = x_{10}(\mathbf{y}) &= \fitRHS{1 - x_{9} - x_{11}} \label{m0647:common:mag:biomd0000000647reduction5} \\*
 &= \fitRHS{1 - y_{5} - y_{6}}.
\end{align}
As such, the corresponding 6-dimensional system is given by
\begin{equation}
\frac{d\mathbf{y}}{dt} =\underbrace{\begin{bmatrix}
0 & 0 & 0 &- g_{11} & g_{11} & g_{11} & 0 & 0 & 0 & 0 & 0 \\
0 & 0 & 0 & 0 & 0 & g_{12} &- g_{12} & g_{12} & 0 & 0 & 0 \\
- g_{13} & g_{13} & 0 & 0 & 0 & 0 & 0 & 0 & g_{13} & 0 & 0 \\
0 & 0 & 0 & 0 & 0 & 0 & 0 & 0 & g_{14} &- g_{14} & g_{14} \\
-1 & 1 & 1 & 0 & 0 & 0 & 0 & 0 & 0 & 0 & 0 \\
0 & 0 &- 1 & 1 &- 1 & 0 & 0 & 0 & 0 & 0 & 0
\end{bmatrix}}_{\hat{S}}\underbrace{\begin{bmatrix}
g_{1} y_{3} y_{5} \\
g_{2} h_{5}(\mathbf{y}) \\
y_{6} \\
g_{3} y_{1} h_{5}(\mathbf{y}) \\
g_{4} y_{6} \\
g_{5} h_{2}(\mathbf{y}) \\
g_{6} y_{2} h_{1}(\mathbf{y}) \\
g_{7} h_{2}(\mathbf{y}) \\
g_{8} h_{4}(\mathbf{y}) \\
g_{9} y_{4} h_{3}(\mathbf{y}) \\
g_{10} h_{4}(\mathbf{y})
\end{bmatrix}}_{\hat{V}(\mathbf{y})}, 
\label{m0647:common:mag:eq:biomd0000000647mathcalV}
\end{equation}
\begingroup
\predisplaypenalty=10000
with
\begin{align}
    h_{1}(\mathbf{y}) &:= \fitRHS{g_{11}^{-1} - g_{12}^{-1} - g_{11}^{-1} y_{1} + g_{12}^{-1} y_{2} - y_{6}}, \\
    h_{2}(\mathbf{y}) &:= \fitRHS{g_{12}^{-1} \left(1 - y_{2} \right)}, \\
    h_{3}(\mathbf{y}) &:= \fitRHS{g_{13}^{-1} - 1 - g_{14}^{-1} - g_{13}^{-1} y_{3} + g_{14}^{-1} y_{4} + y_{5}}, \\
    h_{4}(\mathbf{y}) &:= \fitRHS{g_{14}^{-1} \left(1 - y_{4} \right)}, \\
    h_{5}(\mathbf{y}) &:= \fitRHS{1 - y_{5} - y_{6}}.
\end{align}
\endgroup
\paragraph{Monomial-based Preprocessing}
Using CRNPreprocessor, the optimal choice of retained state variables was found to be $\mathbf{y} = \left(y_i\right)_{i\in\set{1, \dots, 6}}$, where the mapping between $\mathbf{x}$ and $\mathbf{y}$ is explicitly described in \autoref{m0647:common:mon:tab:biomd0000000647_mapping}, corresponding to $E_{\mathrm{mon}}=\set{2,3,6,8,9}$.
\begin{table}[H]
\centering
\resizeboxalt{\textwidth}{!}{$
\begin{tabular}{|c|c|c||c|c|c||c|c|c|}
\hline
\shortstack{\textbf{Corresponding} \\\textbf{Species}} & \shortstack{\textbf{$\mathbf{x}$} \\\textbf{Var}} & \shortstack{\textbf{$\mathbf{y}$} \\\textbf{Var}} & \shortstack{\textbf{Corresponding} \\\textbf{Species}} & \shortstack{\textbf{$\mathbf{x}$} \\\textbf{Var}} & \shortstack{\textbf{$\mathbf{y}$} \\\textbf{Var}} & \shortstack{\textbf{Corresponding} \\\textbf{Species}} & \shortstack{\textbf{$\mathbf{x}$} \\\textbf{Var}} & \shortstack{\textbf{$\mathbf{y}$} \\\textbf{Var}} \\ \hline
$[\mathrm{ERK}]$ & $x_{1}$ & $y_{1}$ & $[\mathrm{MEKPP\_ERK}]$ & $x_{4}$ & $y_{2}$ & $[\mathrm{RKIP}]$ & $x_{5}$ & $y_{3}$ \\
$[\mathrm{RKIPP\_RP}]$ & $x_{7}$ & $y_{4}$ & $[\mathrm{Raf1\_RKIP}]$ & $x_{10}$ & $y_{5}$ & $[\mathrm{Raf1\_RKIP\_ERKPP}]$ & $x_{11}$ & $y_{6}$ \\ \hline
\end{tabular}
$}
\caption{Mapping between $\mathbf{x}$ and $\mathbf{y}$ variables for the preprocessed BIOMD0000000647 system.\label{m0647:common:mon:tab:biomd0000000647_mapping}}
\end{table}
\noindent Solving \eqref{m0647:common:con:eq:biomd0000000647conslaw1}--\eqref{m0647:common:con:eq:biomd0000000647conslaw5} globally as a graph over $\mathbf{y}$-coordinate space leads to
\begin{align}
x_{2} = x_{2}(\mathbf{y}) &= \fitRHS{g_{11} \left(g_{11}^{-1} - x_{1} - x_{4} - x_{11} \right)} \label{m0647:common:mon:biomd0000000647reduction1} \\*
 &= \fitRHS{g_{11} \left(g_{11}^{-1} - y_{1} - y_{2} - y_{6} \right)}, \\[0.2em]
x_{3} = x_{3}(\mathbf{y}) &= \fitRHS{1 - g_{12} x_{4}} \label{m0647:common:mon:biomd0000000647reduction2} \\*
 &= \fitRHS{1 - g_{12} y_{2}}, \\[0.2em]
x_{6} = x_{6}(\mathbf{y}) &= \fitRHS{g_{13}^{-1} - g_{13}^{-1} x_{5} - x_{7} - x_{10} - x_{11}} \label{m0647:common:mon:biomd0000000647reduction3} \\*
 &= \fitRHS{g_{13}^{-1} - g_{13}^{-1} y_{3} - y_{4} - y_{5} - y_{6}}, \\[0.2em]
x_{8} = x_{8}(\mathbf{y}) &= \fitRHS{1 - g_{14} x_{7}} \label{m0647:common:mon:biomd0000000647reduction4} \\*
 &= \fitRHS{1 - g_{14} y_{4}}, \\[0.2em]
x_{9} = x_{9}(\mathbf{y}) &= \fitRHS{1 - x_{10} - x_{11}} \label{m0647:common:mon:biomd0000000647reduction5} \\*
 &= \fitRHS{1 - y_{5} - y_{6}}.
\end{align}
As such, the corresponding 6-dimensional system is given by
\begingroup
\renewcommand{\arraystretch}{0.9}
\begin{equation}
\frac{d\mathbf{y}}{dt} =\underbrace{\begin{bmatrix}
0 & 0 & 1 & 0 & 0 & 0 &- 1 & 1 & 0 & 0 & 0 \\
0 & 0 & 0 & 0 & 0 &- 1 & 1 &- 1 & 0 & 0 & 0 \\
- g_{13} & g_{13} & 0 & 0 & 0 & 0 & 0 & 0 & g_{13} & 0 & 0 \\
0 & 0 & 0 & 0 & 0 & 0 & 0 & 0 &- 1 & 1 &- 1 \\
1 &- 1 & 0 &- 1 & 1 & 0 & 0 & 0 & 0 & 0 & 0 \\
0 & 0 &- 1 & 1 &- 1 & 0 & 0 & 0 & 0 & 0 & 0
\end{bmatrix}}_{\hat{S}}\underbrace{\begin{bmatrix}
g_{1} y_{3} h_{5}(\mathbf{y}) \\
g_{2} y_{5} \\
y_{6} \\
g_{3} y_{5} h_{1}(\mathbf{y}) \\
g_{4} y_{6} \\
g_{5} y_{2} \\
g_{6} y_{1} h_{2}(\mathbf{y}) \\
g_{7} y_{2} \\
g_{8} y_{4} \\
g_{9} h_{3}(\mathbf{y}) h_{4}(\mathbf{y}) \\
g_{10} y_{4}
\end{bmatrix}}_{\hat{V}(\mathbf{y})}, 
\label{m0647:common:mon:eq:biomd0000000647mathcalV}
\end{equation}
\endgroup
with
\begin{align}
    h_{1}(\mathbf{y}) &:= \fitRHS{g_{11} \left(g_{11}^{-1} - y_{1} - y_{2} - y_{6} \right)}, \\
    h_{2}(\mathbf{y}) &:= \fitRHS{1 - g_{12} y_{2}}, \\
    h_{3}(\mathbf{y}) &:= \fitRHS{g_{13}^{-1} - g_{13}^{-1} y_{3} - y_{4} - y_{5} - y_{6}}, \\
    h_{4}(\mathbf{y}) &:= \fitRHS{1 - g_{14} y_{4}}, \\
    h_{5}(\mathbf{y}) &:= \fitRHS{1 - y_{5} - y_{6}}.
\end{align}
For these charts, $(Q,Q_V,Q_\phi)$ equals $(8,25,15)$ under magnitude-based preprocessing and $(5,26,16)$ under monomial-based preprocessing, so the smaller primary cost does not imply smaller structural costs, while the magnitude-based chart also has the smaller condition number $\kappa$. Although $g_{11}=g_{12}$ at the specified numerical values, the constant coefficient $g_{11}^{-1}-g_{12}^{-1}$ in the magnitude-based expression for $h_1$ is not identically zero, and it therefore contributes one term to the symbolic counts, which would instead give $(Q_V,Q_\phi)=(24,14)$ after numerical substitution.
\begin{figure}[!htbp]
\centering
\includegraphics[width=0.95\textwidth]{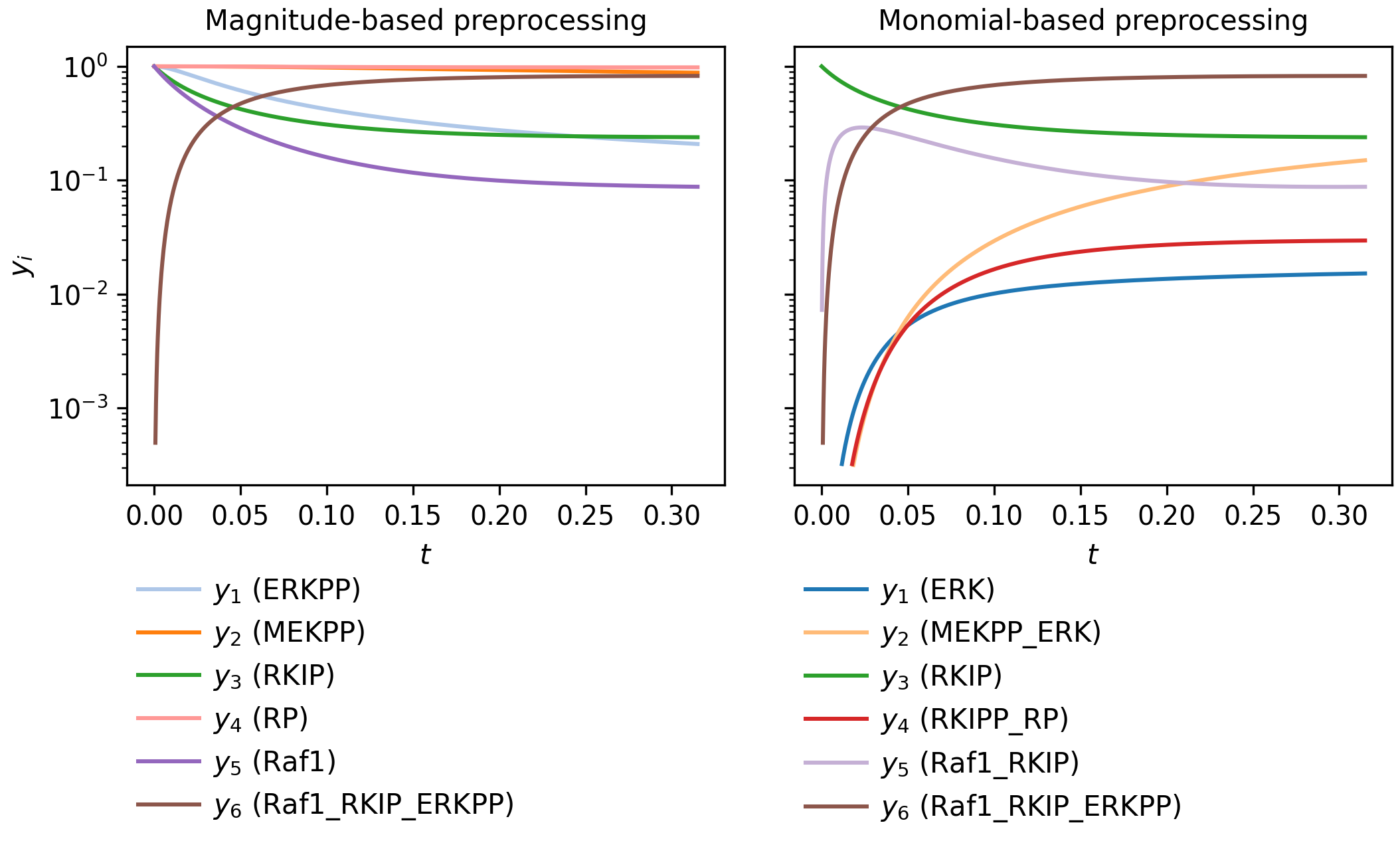}
\caption{Plotted trajectories for the preprocessed BIOMD0000000647 model using magnitude-based (left) and monomial-based (right) preprocessing.}
\label{fig:BIOMD0000000647:laurent-polynomial-preprocessed-trajectories}
\end{figure}

Requiring both free MEKPP and the MEKPP-ERK complex to remain explicit gives $F=\set{3,4}$ and lowers the available conservation rank to $q_F=4<q=5$, in which case $L^F$ consists of rows $2$--$5$ of the displayed conservation matrix. The corresponding eliminated sets are $E_{\mathrm{mag}}=\set{1,6,7,10}$ and $E_{\mathrm{mon}}=\set{1,6,8,9}$, so that either preprocessing approach gives a seven-dimensional system whose trajectories satisfy the residual law $g_{12}^{-1}x_3+x_4=g_{12}^{-1}$, leaving the original compatibility class six-dimensional.
\subsection{Comparison of the Selected Charts}
For comparison, we also consider the feasible eliminated set obtained by scanning the columns of each displayed conservation matrix in increasing order of the state indices, so that a column is accepted whenever it increases the rank and the procedure terminates once $q$ columns have been selected. \Cref{tab:chart-comparison} gives the resulting values of $D(E)$, $Q(E)$ and $N_V(E)$, where $D(E)$ is evaluated over the same observation windows as above and $N_V(E)$ denotes the total number of nonzero state monomials in the entries of $\hat{V}$ after expansion and collection, with the dimensionless parameters kept symbolic.
\begin{table}[!htbp]
\centering
\small
\begin{tabular}{|l|l|c|r|r|r|}
\hline
\textbf{Model} & \textbf{Chart} & $E$ & $D(E)$ & $Q(E)$ & $N_V(E)$ \\ \hline
BIOMD0000000692 & Index order & $\set{1,2,3}$ & $9.847$ & $4$ & $37$ \\
BIOMD0000000692 & Magnitude & $\set{4,6,7}$ & $6.809$ & $5$ & $26$ \\
BIOMD0000000692 & Monomial & $\set{2,5,6}$ & $9.847$ & $4$ & $22$ \\ \hline
BIOMD0000000647 & Index order & $\set{1,3,5,7,9}$ & $5.218$ & $6$ & $30$ \\
BIOMD0000000647 & Magnitude & $\set{1,4,6,7,10}$ & $2.433$ & $8$ & $25$ \\
BIOMD0000000647 & Monomial & $\set{2,3,6,8,9}$ & $4.968$ & $5$ & $25$ \\ \hline
\end{tabular}
\caption{Retained logarithmic deviation and symbolic costs for the selected charts for the BIOMD0000000692 and BIOMD0000000647 examples, compared against index-order chart selection.}
\label{tab:chart-comparison}
\end{table}

As shown in \Cref{tab:chart-comparison}, magnitude-based preprocessing lowers the largest retained logarithmic deviation in both models relative to the choice obtained from the state indices, while monomial-based preprocessing reduces the number of monomials after expansion and collection, even in the Ras model where the primary cost is unchanged. For BIOMD0000000647, the two approaches give $N_V(E)=25$ despite their different values of $Q_V(E)$, since the structural count does not account for the collection of identical state monomials. Because eliminating a small concentration can require subtracting larger terms in \eqref{eq:affine-reconstruction}, errors in the retained variables may become significant relative to the reconstructed concentration, even when the elimination matrix is well conditioned. In the two examples considered here, however, the reconstructed trajectories remain in close agreement with those of the full system over the chosen observation windows, and no negative concentrations were obtained at the points examined.
\section{Conclusion}
In this work, we have developed an automated framework for preprocessing mass-action CRNs that addresses two forms of excess complexity that are closely related in practice but mathematically distinct. Non-dimensionalisation removes the dependence on dimensional units and reduces the number of free parameters that govern the system, while conservation-law reduction removes algebraically redundant state variables that arise because the stoichiometric dynamics evolve on a lower-dimensional subspace than that of the original system. In addition, the row-space formulation separates the existence of an exact reduction from the numerical or symbolic criterion used to prefer one chart over another.\\~\\
Magnitude-based preprocessing uses trajectories over a prescribed observation window to preferentially remove, subject to feasibility, variables with the largest logarithmic deviations from unity, which provably minimises the largest deviation among the retained variables, leaving coordinates that are better balanced for subsequent numerical work. Monomial-based preprocessing, on the other hand, addresses the symbolic cost of repeatedly substituting eliminated variables into reaction monomials by minimising their total substitution frequency, while structural complexity and numerical conditioning distinguish charts with the same primary cost. Neither criterion changes the underlying model, but each chooses, for a different purpose, how the same conserved dynamics should be coordinatised.\\~\\
We have implemented these methods in the open-source package CRNPreprocessor and demonstrated, using two real-world biochemical examples, how the two preprocessing approaches can lead to different choices of retained variables for the same dimensionless model because they encode different downstream requirements. CRNPreprocessor therefore turns what is usually an implicit pivoting decision into an explicit and reproducible optimisation, while retaining the original dynamics and producing the reconstruction formulae required to move between full and reduced variables. Since exactness is separated from the selection objective, further criteria, for example, based on the geometry of the reduced domain, the sensitivity of prescribed observables, or the sparsity of higher derivatives can be incorporated within the same feasible-basis framework without altering the reduction itself. The principal outcome is therefore not a single canonical reduced model, but a systematic method for constructing exact representations whose coordinates are chosen to support the analysis that follows, one that potentially scales to the high-dimensional mass-action models pervasive across the quantitative life and physical sciences.
\section{CRediT authorship contribution statement}
\textbf{Georgio Hawi}: conceptualisation, data curation, formal analysis, investigation, methodology, project administration, resources, software, validation, visualisation, writing --- original draft, writing --- review \& editing. \\
\textbf{Martin Wechselberger}: conceptualisation, formal analysis, funding acquisition, investigation, methodology, project administration, resources, supervision, validation, visualisation, writing --- original draft, writing --- review \& editing. 
\section{Declaration of Competing Interests}
The authors declare that they have no known competing financial interests or personal relationships that could have appeared to influence the work reported in this paper.
\section{Data availability}
All data and procedures are available within the manuscript. Source code and usage instructions for CRNPreprocessor are available at \url{https://github.com/georgio-hawi/crnpreprocessor}.
\section{Acknowledgements}
GH and MW gratefully acknowledge support from the Australian Research Council Discovery Projects scheme (DP220101817 and DP260100522).
\putbib[References]
\end{bibunit}

\begin{thebibliography}{10}

\bibitem{CRNNondimpaper}
Hawi G, Wechselberger M.
\newblock {A}lgorithmic {N}on-dimensionalisation of {P}olynomial {D}ynamical {S}ystems with {CRNNondim}; 2026.
\newblock Preprint, arXiv:2611.04127.
\newblock Available from: \url{https://arxiv.org/abs/2611.04127}.

\bibitem{Strogatz2018}
Strogatz SH.
\newblock {N}onlinear {D}ynamics and {C}haos.
\newblock CRC Press; 2018.
\newblock Available from: \url{https://doi.org/10.1201/9780429492563}.

\bibitem{Hethcote2000}
Hethcote HW.
\newblock {T}he {M}athematics of {I}nfectious {D}iseases.
\newblock SIAM Review. 2000 Jan;42(4):599-653.
\newblock Available from: \url{https://doi.org/10.1137/S0036144500371907}.

\bibitem{Volterra1926}
Volterra V.
\newblock {F}luctuations in the {A}bundance of a {S}pecies considered {M}athematically.
\newblock Nature. 1926 Oct;118(2972):558-60.
\newblock Available from: \url{https://doi.org/10.1038/118558a0}.

\bibitem{Horn1972}
Horn F, Jackson R.
\newblock {G}eneral mass action kinetics.
\newblock Archive for Rational Mechanics and Analysis. 1972 Jan;47(2):81-116.
\newblock Available from: \url{https://doi.org/10.1007/BF00251225}.

\bibitem{kermack1927contribution}
Kermack WO, McKendrick AG.
\newblock {A} contribution to the mathematical theory of epidemics.
\newblock Proceedings of the royal society of london Series A, Containing papers of a mathematical and physical character. 1927;115(772):700-21.
\newblock Available from: \url{https://doi.org/10.1098/rspa.1927.0118}.

\bibitem{Feinberg1987}
Feinberg M.
\newblock {C}hemical reaction network structure and the stability of complex isothermal reactors---{I}. The deficiency zero and deficiency one theorems.
\newblock Chemical Engineering Science. 1987;42(10):2229-68.
\newblock Available from: \url{https://doi.org/10.1016/0009-2509(87)80099-4}.

\bibitem{Feinberg1988}
Feinberg M.
\newblock {C}hemical reaction network structure and the stability of complex isothermal reactors—{II}. {M}ultiple steady states for networks of deficiency one.
\newblock Chemical Engineering Science. 1988;43(1):1-25.
\newblock Available from: \url{https://doi.org/10.1016/0009-2509(88)87122-7}.

\bibitem{Feinberg2019}
Feinberg M.
\newblock {F}oundations of {C}hemical {R}eaction {N}etwork {T}heory.
\newblock Springer International Publishing; 2019.
\newblock Available from: \url{https://doi.org/10.1007/978-3-030-03858-8}.

\bibitem{Buckingham1914}
Buckingham E.
\newblock {O}n {P}hysically {S}imilar {S}ystems; {I}llustrations of the {U}se of {D}imensional {E}quations.
\newblock Physical Review. 1914 Oct;4(4):345-76.
\newblock Available from: \url{https://doi.org/10.1103/PhysRev.4.345}.

\bibitem{Barenblatt2003}
Barenblatt GI.
\newblock {S}caling.
\newblock Cambridge University Press; 2003.
\newblock Available from: \url{https://doi.org/10.1017/CBO9780511814921}.

\bibitem{Goeke2013}
Goeke A, Walcher S.
\newblock {Q}uasi-{S}teady {S}tate: {S}earching for and {U}tilizing {S}mall {P}arameters.
\newblock In: Recent Trends in Dynamical Systems. Springer Basel; 2013. p. 153-78.
\newblock Available from: \url{https://doi.org/10.1007/978-3-0348-0451-6_8}.

\bibitem{Goeke2015}
Goeke A, Walcher S, Zerz E.
\newblock {D}etermining ``small parameters'' for quasi-steady state.
\newblock Journal of Differential Equations. 2015 Aug;259(3):1149-80.
\newblock Available from: \url{https://doi.org/10.1016/j.jde.2015.02.038}.

\bibitem{Feliu2022}
Feliu E, Walcher S, Wiuf C.
\newblock {C}ritical {P}arameters for {S}ingular {P}erturbation {R}eductions of {C}hemical {R}eaction {N}etworks.
\newblock Journal of Nonlinear Science. 2022 Sep;32(6):83.
\newblock Available from: \url{https://doi.org/10.1007/s00332-022-09843-4}.

\bibitem{Lapuz2026}
Lapuz TEF, Wechselberger M.
\newblock {C}oordinate-{I}ndependent {M}odel {R}eductions of {C}hemical {R}eaction {N}etworks {B}ased on {G}eometric {S}ingular {P}erturbation {T}heory.
\newblock SIAM Journal on Life Sciences. 2026;1(2):163-201.
\newblock Available from: \url{https://epubs.siam.org/doi/abs/10.1137/25M1785022}.

\bibitem{Hairer1996}
Hairer E, Wanner G.
\newblock {S}olving {O}rdinary {D}ifferential {E}quations {II}.
\newblock Springer Berlin Heidelberg; 1996.
\newblock Available from: \url{https://doi.org/10.1007/978-3-642-05221-7}.

\bibitem{Aris1965}
Aris R.
\newblock {P}rolegomena to the rational analysis of systems of chemical reactions.
\newblock Archive for Rational Mechanics and Analysis. 1965 Jan;19:81-99.
\newblock Available from: \url{https://doi.org/10.1007/BF00282276}.

\bibitem{Reder1988}
Reder C.
\newblock {M}etabolic control theory: {A} structural approach.
\newblock Journal of Theoretical Biology. 1988 Nov;135(2):175-201.
\newblock Available from: \url{https://doi.org/10.1016/S0022-5193(88)80073-0}.

\bibitem{SauroIngalls2004}
Sauro HM, Ingalls B.
\newblock {C}onservation analysis in biochemical networks: computational issues for software writers.
\newblock Biophysical Chemistry. 2004 Apr;109(1):1-15.
\newblock Available from: \url{https://doi.org/10.1016/j.bpc.2003.08.009}.

\bibitem{Vallabhajosyula2006}
Vallabhajosyula RR, Chickarmane V, Sauro HM.
\newblock {C}onservation analysis of large biochemical networks.
\newblock Bioinformatics. 2006 Feb;22(3):346-53.
\newblock Available from: \url{https://doi.org/10.1093/bioinformatics/bti800}.

\bibitem{Olivier2005}
Olivier BG, Rohwer JM, Hofmeyr JHS.
\newblock {M}odelling cellular systems with {PySCeS}.
\newblock Bioinformatics. 2005 Feb;21(4):560-1.
\newblock Available from: \url{https://doi.org/10.1093/bioinformatics/bti046}.

\bibitem{Hoops2006}
Hoops S, Sahle S, Gauges R, Lee C, Pahle J, Simus N, et~al.
\newblock {COPASI}---a {CO}mplex {PA}thway {SI}mulator.
\newblock Bioinformatics. 2006 Dec;22(24):3067-74.
\newblock Available from: \url{https://doi.org/10.1093/bioinformatics/btl485}.

\bibitem{Bedaso2018}
Bedaso Y, Bergmann FT, Choi K, Medley K, Sauro HM.
\newblock {A} portable structural analysis library for reaction networks.
\newblock BioSystems. 2018 Jul;169--170:20-5.
\newblock Available from: \url{https://doi.org/10.1016/j.biosystems.2018.05.008}.

\bibitem{Loman2023}
Loman TE, Ma Y, Ilin V, Gowda S, Korsbo N, Yewale N, et~al.
\newblock {C}atalyst: fast and flexible modeling of reaction networks.
\newblock PLOS Computational Biology. 2023 Oct;19(10):e1011530.
\newblock Available from: \url{https://doi.org/10.1371/journal.pcbi.1011530}.

\bibitem{LemaireTemperville2014}
Lemaire F, Temperville A.
\newblock On defining and computing ``good'' conservation laws.
\newblock In: Mendes P, Dada JO, Smallbone K, editors. Computational Methods in Systems Biology. vol. 8859 of Lecture Notes in Computer Science. Cham: Springer International Publishing; 2014. p. 1-19.
\newblock Available from: \url{https://doi.org/10.1007/978-3-319-12982-2_1}.

\bibitem{FeliuWiuf2012}
Feliu E, Wiuf C.
\newblock {V}ariable elimination in chemical reaction networks with mass-action kinetics.
\newblock SIAM Journal on Applied Mathematics. 2012;72(4):959-81.
\newblock Available from: \url{https://doi.org/10.1137/110847305}.

\bibitem{Edmonds1971}
Edmonds J.
\newblock {M}atroids and the greedy algorithm.
\newblock Mathematical Programming. 1971 Dec;1:127-36.
\newblock Available from: \url{https://doi.org/10.1007/BF01584082}.

\bibitem{Gale1968}
Gale D.
\newblock {O}ptimal assignments in an ordered set: {A}n application of matroid theory.
\newblock Journal of Combinatorial Theory. 1968 Mar;4(2):176-80.
\newblock Available from: \url{https://doi.org/10.1016/S0021-9800(68)80039-0}.

\bibitem{Oxley2011}
Oxley J.
\newblock {M}atroid {T}heory.
\newblock 2nd ed. Oxford University Press; 2011.
\newblock Available from: \url{https://doi.org/10.1093/acprof:oso/9780198566946.001.0001}.

\bibitem{BioModels2020}
Malik-Sheriff RS, Glont M, Nguyen TVN, Tiwari K, Roberts MG, Xavier A, et~al.
\newblock BioModels---15 years of sharing computational models in life science.
\newblock Nucleic Acids Research. 2020;48(D1):D407-15.
\newblock Available from: \url{https://doi.org/10.1093/nar/gkz1055}.

\bibitem{Martin1990}
Martin GA, Viskochil D, Bollag G, McCabe PC, Crosier WJ, Haubruck H, et~al.
\newblock The GAP-related domain of the neurofibromatosis type 1 gene product interacts with ras p21.
\newblock Cell. 1990;63(4):843-9.
\newblock Available from: \url{https://doi.org/10.1016/0092-8674(90)90150-D}.

\bibitem{Phillips2003}
Phillips RA, Hunter JL, Eccleston JF, Webb MR.
\newblock The mechanism of {Ras} {GTPase} activation by neurofibromin.
\newblock Biochemistry. 2003;42(13):3956-65.
\newblock Available from: \url{https://doi.org/10.1021/bi027316z}.

\bibitem{Yeung1999}
Yeung K, Seitz T, Li S, Janosch P, McFerran B, Kaiser C, et~al.
\newblock Suppression of Raf-1 kinase activity and MAP kinase signalling by RKIP.
\newblock Nature. 1999;401:173-7.
\newblock Available from: \url{https://doi.org/10.1038/43686}.

\bibitem{Cho2003}
Cho KH, Shin SY, Kim HW, Wolkenhauer O, McFerran B, Kolch W.
\newblock Mathematical Modeling of the Influence of {RKIP} on the {ERK} Signaling Pathway.
\newblock In: Computational Methods in Systems Biology. vol. 2602 of Lecture Notes in Computer Science. Springer; 2003. p. 127-41.
\newblock Available from: \url{https://doi.org/10.1007/3-540-36481-1_11}.

\bibitem{Meurer2017}
Meurer A, Smith CP, Paprocki M, {\v C}ert{\'i}k O, Kirpichev SB, Rocklin M, et~al.
\newblock {S}ymPy: symbolic computing in {P}ython.
\newblock PeerJ Computer Science. 2017 Jan;3:e103.
\newblock Available from: \url{https://doi.org/10.7717/peerj-cs.103}.

\bibitem{Harris2020}
Harris CR, Millman KJ, van~der Walt SJ, Gommers R, Virtanen P, Cournapeau D, et~al.
\newblock {A}rray programming with {NumPy}.
\newblock Nature. 2020 Sep;585(7825):357-62.
\newblock Available from: \url{https://doi.org/10.1038/s41586-020-2649-2}.

\bibitem{Virtanen2020}
Virtanen P, Gommers R, Oliphant TE, Haberland M, Reddy T, Cournapeau D, et~al.
\newblock {SciPy} 1.0: fundamental algorithms for scientific computing in {P}ython.
\newblock Nature Methods. 2020 Feb;17(3):261-72.
\newblock Available from: \url{https://doi.org/10.1038/s41592-019-0686-2}.

\bibitem{Hairer1999}
Hairer E, Wanner G.
\newblock {S}tiff differential equations solved by {R}adau methods.
\newblock Journal of Computational and Applied Mathematics. 1999 Nov;111(1--2):93-111.
\newblock Available from: \url{https://doi.org/10.1016/S0377-0427(99)00134-X}.

\bibitem{Peyssonnaux2001}
Peyssonnaux C, Eychène A.
\newblock {T}he {R}af/{MEK}/{ERK} pathway: new concepts of activation.
\newblock Biology of the Cell. 2001 Sep;93(1-2):53-62.
\newblock Available from: \url{https://doi.org/10.1016/S0248-4900(01)01125-X}.

\end{thebibliography}
\end{document}